\documentclass[11pt]{article}

\usepackage[margin=1in]{geometry}
\usepackage{amsmath,amssymb,amsthm,mathtools}
\usepackage{booktabs}
\usepackage{array,tabularx}
\usepackage{enumitem}
\usepackage{float}
\usepackage{algorithm}
\usepackage{algpseudocode}
\algrenewcommand\algorithmicrequire{\textbf{Input:}}
\algrenewcommand\algorithmicensure{\textbf{Output:}}
\usepackage{graphicx}
\graphicspath{{figures/}}
\usepackage{tikz}
\usetikzlibrary{arrows.meta,positioning,calc,fit,backgrounds}
\usepackage{microtype}
\usepackage{xcolor}
\usepackage{hyperref}

\hypersetup{
  colorlinks=true,
  linkcolor=blue!50!black,
  citecolor=blue!50!black,
  urlcolor=blue!50!black
}

\newtheorem{theorem}{Theorem}[section]
\newtheorem{proposition}[theorem]{Proposition}
\newtheorem{lemma}[theorem]{Lemma}
\newtheorem{corollary}[theorem]{Corollary}
\theoremstyle{definition}
\newtheorem{construction}[theorem]{Construction}
\newtheorem{definition}[theorem]{Definition}
\newtheorem{assumption}[theorem]{Assumption}
\newtheorem{example}[theorem]{Example}
\theoremstyle{remark}
\newtheorem{remark}[theorem]{Remark}

\newcommand{\R}{\mathbb R}
\newcommand{\dd}{\mathrm d}
\newcommand{\eps}{\varepsilon}
\newcommand{\cO}{\mathcal O}
\newcommand{\Id}{\mathrm{Id}}
\newcommand{\PN}{P_{\!N}}
\newcommand{\PT}{P_{\!T}}
\newcommand{\safe}{\mathrm{safe}}
\newcommand{\raw}{\mathrm{raw}}
\newcommand{\can}{\mathrm{can}}

\newcommand{\grad}{\nabla}
\newcommand{\pb}[2]{\{#1,#2\}}
\title{Barrier-Safe Poisson Integrators for Collision Avoidance via Symplectic Realizations}
\author{%
David Mart\'in de Diego\thanks{\raggedright Instituto de Ciencias Matem\'aticas
(CSIC--UAM--UC3M--UCM), Madrid, Spain. Email:
\mbox{\href{mailto:david.martin@icmat.es}{\nolinkurl{david.martin@icmat.es}}}.}
\and
Miguel Vaquero\thanks{\raggedright School of Science and Technology, IE University, Madrid,
Spain. Email:
\mbox{\href{mailto:miguel.vaquero@ie.edu}{\nolinkurl{miguel.vaquero@ie.edu}}}.}}
\date{}
\hypersetup{%
  pdftitle={Barrier-Safe Poisson Integrators for Collision Avoidance via Symplectic Realizations},
  pdfauthor={David Mart\'in de Diego, Miguel Vaquero}
}

\begin{document}
\maketitle

\begin{abstract}
Obstacle avoidance in Hamiltonian systems is often enforced by modifying the
Hamiltonian, projecting the computed state, or altering the equations of motion.
We instead encode a regular barrier function $b$, where $b>0$ is the safe zone, directly into the Poisson geometry.
Using a Riemannian splitting into normal and tangential directions, we construct
a smooth $b$-Poisson tensor on a cotangent bundle for which every Hamiltonian
flow satisfies $\dot b=b\,a_H$ near the obstacle boundary, for $a_H$ described in the text.  Consequently, each connected component of
$\{b\neq0\}$, and in particular the safe region $\{b>0\}$, is invariant
independently of the Hamiltonian.  At the discrete level, we build on the
Karasev--Hamilton--Jacobi framework of Cabrera, Mart\'in de Diego, and Vaquero
\cite{CabreraMartinVaquero2024} to construct a method that is exactly safe and  preserves the Poisson geometry to any prescribed finite order $n$.  The
construction extends to disjoint neighborhoods of obstacle boundaries, and numerical experiments
confirm the predicted orders and demonstrate the prevention of barrier crossings.
\end{abstract}

\section{Introduction}
\label{sec:introduction}

\subsection{Safety as a modeling and numerical problem}

Obstacle avoidance is a basic requirement in robotics, autonomous navigation,
motion planning, and the simulation of mechanical systems subject to forbidden
regions.  At its most elementary, the problem is described by a smooth barrier
function on the configuration space, $Q$
\[
 b\colon Q\longrightarrow\R,
 \qquad
 \Omega=\{q\in Q:b(q)>0\},
 \qquad
 Z_Q=\{q\in Q:b(q)=0\},
\]
where $\Omega$ is the safe region and $Z_Q$ is the obstacle boundary. We consider safety at two levels: continuous and discrete.
In both cases, the requirement is the same: a trajectory
starting in $\Omega$ should remain there for as long as it
exists. However, continuous safety does not automatically
carry over to the numerical discretization: a numerical step
may leave $\Omega$ even when the exact flow cannot.

Obstacle avoidance can be enforced through several components of a dynamical
model. Artificial potential fields and navigation functions modify the energy
landscape or the driving vector field \cite{Khatib1986,RimonKoditschek1992}.
Geometric approaches modify the Riemannian metric, for example by replacing an
incomplete metric with a complete one to prevent trajectories from reaching a
boundary \cite{AcoBloMa2026}. Control barrier functions enforce invariance through
the control input, with corresponding formulations for discrete-time systems
\cite{AmesEtAl2019,FreireNicotra2023}. Dynamical-system modulation changes the
normal and tangential components of a vector field near an obstacle
\cite{KhansariBillard2012}. At the numerical level, projection methods correct
tentative steps to satisfy constraints; although suitable constructions can
preserve geometric structure for particular equality-constrained systems, a
generic projection need not do so \cite{HairerLubichWanner2006}.

For Hamiltonian systems, this suggests a different question:
can obstacle avoidance be encoded directly into the Poisson
geometry, while leaving the original Hamiltonian dynamics
unchanged away from the obstacle boundary?
Since Hamiltonian dynamics is determined by both the Hamiltonian
$H$ and the Poisson tensor $\Pi$, we seek to modify the latter
so that the safe region becomes invariant for every Hamiltonian.
Crucially, this modification should be localized near the
obstacle boundary, recovering the original Poisson structure,
and hence the original dynamics, away from it.
At the discrete level, we then seek numerical methods that
guarantee safety at every accepted node while preserving
the modified Poisson geometry to a prescribed finite order.

\subsection{Approach and contributions}
\label{ssec:intro-approach}

Our approach begins with the pair $(\Pi_{\can},H)$ on $T^*Q$, where
$\Pi_{\can}$ is the canonical Poisson tensor associated with the canonical
symplectic form.  We keep the Hamiltonian and build the barrier into the Poisson
tensor, replacing $\Pi_{\can}$ with a barrier-adapted tensor $\Pi_b$.
This modification is confined to a neighborhood
of the obstacle boundary: $\Pi_b$ agrees with $\Pi_{\can}$ outside that
neighborhood, so the original Hamiltonian dynamics is unchanged there.
A Riemannian metric is used to separate the direction
normal to the wall from the directions tangent to it.  If $P_N$ and $P_T$ are
the corresponding projectors, the near-wall scaling is
\begin{equation}
 B=P_T+bP_N.
 \label{eq:intro-frame}
\end{equation}
Tangential directions are unchanged, while the normal direction is attenuated
as the wall is approached and vanishes at $b=0$.  Transporting $\Pi_{\can}$ through the
dual fiber map induced by $B$ gives a smooth Poisson tensor $\Pi_b$.  It is
symplectic away from the lifted wall $\widetilde Z=\pi_Q^{-1}(Z_Q)\subset T^*Q$ and loses rank transversally
on that hypersurface.

The dynamical consequence of the mentioned geometric change is independent of the Hamiltonian.  As proved in
Theorem~\ref{thm:continuous-safety}, every smooth $H$ satisfies near the obstacle boundary
\begin{equation}
 \dot b=\pb{b}{H}=b\,a_H,
 \label{eq:intro-multiplicative}
\end{equation}
where $a_H$ is a smooth rate determined by $H$ and the adapted geometry.
Along a solution remaining in that neighborhood,
\begin{equation}
 b(t)=b(0)\exp\!\left(\int_0^t a_H(z(s))\,\dd s\right).
 \label{eq:intro-barrier-solution}
\end{equation}
Since any crossing of the obstacle boundary would have to pass through this
neighborhood, this guarantees that $b(0)>0$ implies $b(t)>0$ for every
forward time at which the solution exists in the working domain.
This realizes a standard $b$-Poisson,
or log-symplectic, structure \cite{GuilleminMirandaPires2014,Radko2002} from a
prescribed obstacle and metric.  The continuous contribution is this
\emph{explicit barrier construction and its Hamiltonian-independent safety law}; the local
normal form itself is established geometry.

The discrete contribution addresses a different difficulty. A smooth family of
exact Poisson diffeomorphisms for $\Pi_b$, starting at the identity and defined
on a neighborhood of the wall, preserves the rank-drop hypersurface and, for
sufficiently small steps, its safe side. General constructions of such integrators
are available, but their implementation requires geometric data that are difficult
to compute explicitly for a general Poisson tensor. The Karasev--Hamilton--Jacobi
construction of Cabrera, Mart\'in de Diego, and Vaquero
\cite{CabreraMartinVaquero2024} addresses this difficulty through finite-order
approximations of symplectic realizations. The resulting uncorrected numerical map preserves
the Poisson geometry to a prescribed order, but its additive endpoint error can
change the sign of the barrier when the exact endpoint lies sufficiently close
to the wall. Approximate Poisson preservation therefore does not by itself
guarantee safety. We restore positivity by correcting its endpoint, ensuring
exact safety at every accepted node. On the local domains specified below,
this correction enters at the first neglected order of the Poisson geometry,
$\cO(\eps^{n+1})$ in $C^1$, and therefore retains the prescribed Poisson order.

The discrete construction is based on a simple idea: modify the
level set of $b$ on which the numerical integrator lands, while
leaving its prescribed approximation order unchanged.
The multiplicative barrier law~\eqref{eq:intro-barrier-solution}
suggests how to choose this new level.
For the uncorrected integrator $F_{\eps,\tau}$, we first expand the
barrier ratio $b(F_{\eps,\tau}(x))/b(x)$ in powers of $\eps$ up to
order $n$. We then compose this expansion with the formal power series
of the logarithm, retaining terms through order $n$. Denoting the
resulting polynomial by $L_n$, we prescribe the new landing level
\begin{equation}
    b_{\safe}=b(x)\exp(L_n).
    \label{eq:intro-safe-target}
\end{equation}
This level is strictly positive whenever $b(x)>0$, while agreeing
with the uncorrected barrier value through order $n$.

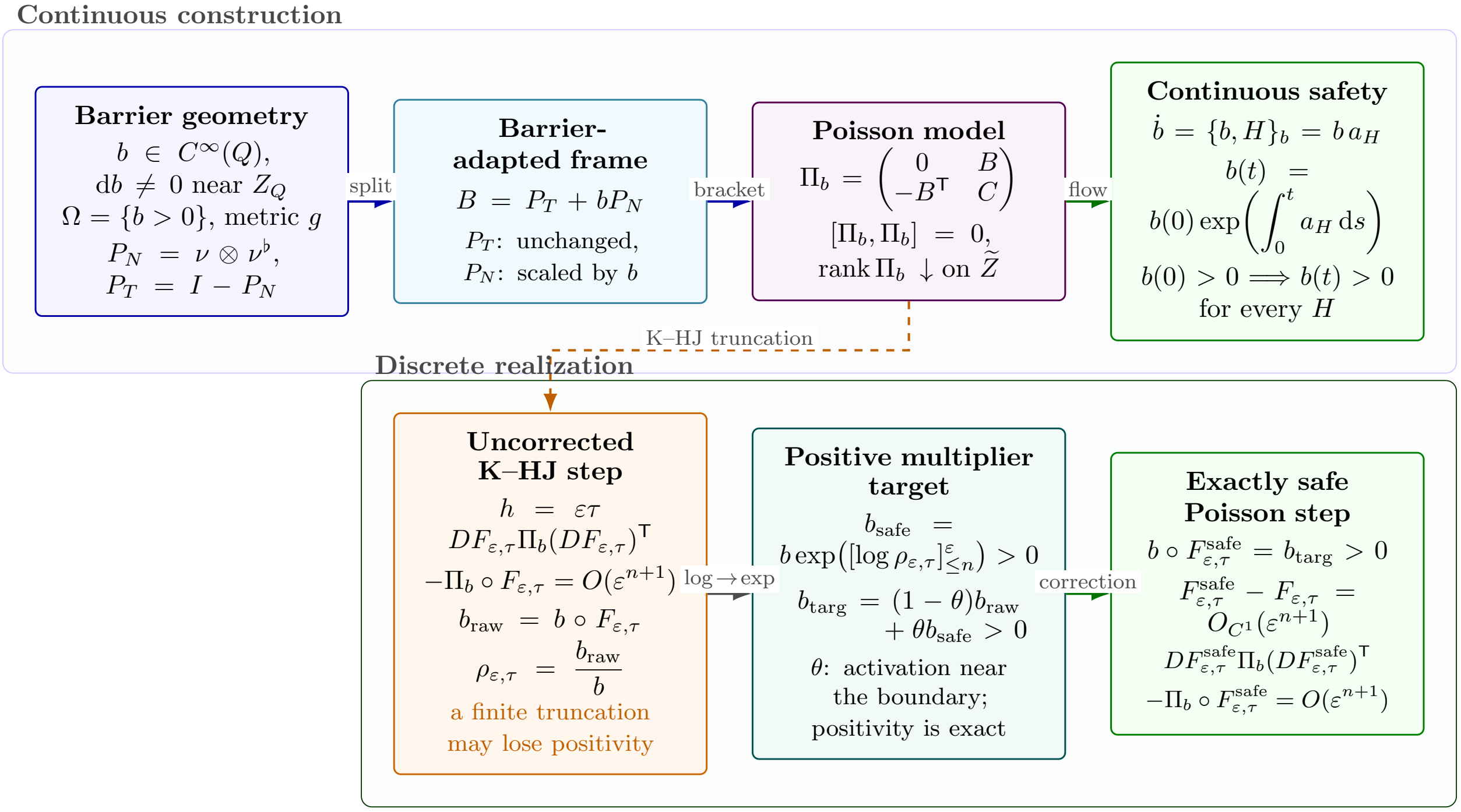
\begin{figure}[htbp]
\centering
\resizebox{\textwidth}{!}{%
\begin{tikzpicture}[
  x=1cm,
  y=1cm,
  >=Latex,
  font=\small,
  box/.style={
    draw=black!55,
    rounded corners=2.5pt,
    line width=0.65pt,
    fill=white,
    align=center,
    text width=3.65cm,
    minimum height=2.25cm,
    inner sep=7pt
  },
  inputbox/.style={box,draw=blue!65!black,fill=blue!4},
  geombox/.style={box,draw=cyan!55!black,fill=cyan!5},
  poissonbox/.style={box,draw=violet!65!black,fill=violet!5},
  safebox/.style={box,draw=green!50!black,fill=green!5},
  rawbox/.style={box,draw=orange!80!black,fill=orange!7},
  targetbox/.style={box,draw=teal!65!black,fill=teal!5},
  arrow/.style={-Latex,line width=0.9pt,draw=black!70},
  geomarrow/.style={arrow,draw=blue!65!black},
  safearrow/.style={arrow,draw=green!45!black},
  discretize/.style={arrow,dashed,draw=orange!75!black},
  flowlabel/.style={font=\scriptsize,fill=white,inner sep=1.5pt,text=black!70},
  bandlabel/.style={font=\bfseries\small,text=black!72,anchor=west}
]

% Continuous Poisson construction.
\node[inputbox] (data) at (0,0) {%
  \textbf{Barrier geometry}\\[2pt]
  $b\in C^\infty(Q)$, $\dd b\neq0$ near $Z_Q$\\
  $\Omega=\{b>0\}$, metric $g$\\[2pt]
  $P_N=\nu\otimes\nu^\flat$, $P_T=I-P_N$
};

\node[geombox] (frame) at (4.75,0) {%
  \textbf{Barrier-adapted frame}\\[3pt]
  $B=P_T+bP_N$\\[3pt]
  \footnotesize $P_T$: unchanged, \qquad $P_N$: scaled by $b$
};

\node[poissonbox] (tensor) at (9.50,0) {%
  \textbf{Poisson model}\\[2pt]
  $\displaystyle
    \Pi_b=
    \begin{pmatrix}
      0&B\\[-1pt]-B^{\mathsf T}&C
    \end{pmatrix}$\\[3pt]
  $[\Pi_b,\Pi_b]=0$, \quad
  $\operatorname{rank}\Pi_b\downarrow$ on $\widetilde Z$
};

\node[safebox] (continuous) at (14.25,0) {%
  \textbf{Continuous safety}\\[3pt]
  $\dot b=\{b,H\}_b=b\,a_H$\\[3pt]
  $\displaystyle b(t)=b(0)
    \exp\!\left(\int_0^t a_H\,\dd s\right)$\\[3pt]
  $b(0)>0\Longrightarrow b(t)>0$ for every $H$
};

\draw[geomarrow] (data) --
  node[flowlabel,above]{split} (frame);
\draw[geomarrow] (frame) --
  node[flowlabel,above]{bracket} (tensor);
\draw[safearrow] (tensor) --
  node[flowlabel,above]{flow} (continuous);

% Discrete safe construction.
\node[rawbox] (raw) at (4.75,-5.20) {%
  \textbf{Uncorrected}\\[-1pt]
  \textbf{K--HJ step}\\[2pt]
  $h=\varepsilon\tau$\\[2pt]
  $\begin{gathered}
    DF_{\varepsilon,\tau}\Pi_b(DF_{\varepsilon,\tau})^{\mathsf T}\\[-1pt]
    -\Pi_b\circ F_{\varepsilon,\tau}=O(\varepsilon^{n+1})
  \end{gathered}$\\[3pt]
  $b_{\mathrm{raw}}=b\circ F_{\varepsilon,\tau}$\\[1pt]
  $\displaystyle\rho_{\varepsilon,\tau}=\frac{b_{\mathrm{raw}}}{b}$\\[2pt]
  \textcolor{orange!75!black}{\footnotesize a finite truncation may lose positivity}
};

\node[targetbox] (target) at (9.50,-5.20) {%
  \textbf{Positive multiplier}\\[-1pt]
  \textbf{target}\\[2pt]
  $\displaystyle
    b_{\mathrm{safe}}
      =b\exp\!\left(
        [\log\rho_{\varepsilon,\tau}]^{\varepsilon}_{\le n}
      \right)>0$\\[5pt]
  $b_{\mathrm{targ}}=(1-\theta)b_{\mathrm{raw}}$\\[-1pt]
  $\hphantom{b_{\mathrm{targ}}={}}+\theta b_{\mathrm{safe}}>0$\\[3pt]
  \footnotesize $\theta$: activation near the boundary;\\
  positivity is exact
};

\node[safebox] (discrete) at (14.25,-5.20) {%
  \textbf{Exactly safe Poisson step}\\[2pt]
  $b\circ F^{\mathrm{safe}}_{\varepsilon,\tau}
    =b_{\mathrm{targ}}>0$\\[2pt]
  $F^{\mathrm{safe}}_{\varepsilon,\tau}
     -F_{\varepsilon,\tau}=O_{C^1}(\varepsilon^{n+1})$\\[2pt]
  {\footnotesize $\begin{gathered}
    DF^{\mathrm{safe}}_{\varepsilon,\tau}\Pi_b
      (DF^{\mathrm{safe}}_{\varepsilon,\tau})^{\mathsf T}\\[-1pt]
    -\Pi_b\circ F^{\mathrm{safe}}_{\varepsilon,\tau}
      =O(\varepsilon^{n+1})
  \end{gathered}$}
};

\draw[discretize]
  (tensor.south) -- ++(0,-0.65) -|
  node[flowlabel,pos=0.25,above]{K--HJ truncation} (raw.north);
\draw[arrow] (raw) --
  node[flowlabel,above]{$\log\!\to\!\exp$}
  (target);
\draw[safearrow] (target) --
  node[flowlabel,above]{correction}
  (discrete);

% Layer labels and subtle grouping.
\begin{scope}[on background layer]
  \node[fit=(data)(continuous),rounded corners=4pt,draw=blue!20,
        fill=blue!1,inner sep=12pt] (continuousband) {};
  \node[fit=(raw)(discrete),rounded corners=4pt,draw=green!20!black,
        fill=green!1,inner sep=12pt] (discreteband) {};
\end{scope}
\node[bandlabel] at ($(continuousband.north west)+(0.05,0.20)$)
  {Continuous construction};
\node[bandlabel] at ($(discreteband.north west)+(0.05,0.20)$)
  {Discrete realization};

\end{tikzpicture}%
}
\caption{The Poisson-safe construction.  A regular barrier and a metric determine
the adapted frame $B=P_T+bP_N$ and hence a genuine Poisson tensor $\Pi_b$ whose
Hamiltonian flows preserve the safe component.  An uncorrected K--HJ step is Poisson to
order $n$ but need not preserve the sign of $b$.  Exponentiating the
$\varepsilon$-truncated logarithm of its barrier multiplier gives a positive
target, which is realized by a transverse correction of size
$O_{C^1}(\varepsilon^{n+1})$.  The corrected step is therefore exactly safe at
accepted nodes without lowering the prescribed Poisson order.}
\label{fig:poisson-safe-construction}
\end{figure}

We then move the uncorrected endpoint transversely to the
level sets of $b$ until it reaches the prescribed positive
level. The key result is that this correction is
$\cO(\eps^{n+1})$ in $C^1$, so the resulting method is
exactly safe at every accepted node without lowering the
prescribed Poisson order (Theorem~\ref{thm:main-safety}).
The smooth extension of the required coefficients to the
obstacle boundary, which makes this estimate uniform,
is established using an exact Poisson comparator
(Lemma~\ref{lem:invariant-ideal} and
Proposition~\ref{prop:smooth-comparison}).
Figure~\ref{fig:poisson-safe-construction} summarizes the
barrier-adapted Poisson geometry and the discrete correction
that guarantees safety at every accepted node.

\subsection{Relation with existing literature}
\label{ssec:intro-literature}

\paragraph{Obstacle avoidance and safety.}
Artificial potential fields are among the classical approaches to real-time
obstacle avoidance \cite{Khatib1986}; navigation functions place this construction
on a more global mathematical footing for suitable obstacle geometries
\cite{RimonKoditschek1992}.  These methods modify the energy landscape or the
gradient dynamics. Control barrier functions instead express safety as forward invariance and impose
a differential inequality by selecting an admissible control
\cite{AmesEtAl2019}.  Discrete-time barrier functions similarly formulate
controlled invariance for a discrete model \cite{FreireNicotra2023}.  Our objective
is different: no control input is required, and the safe component is invariant for
every Hamiltonian associated with the constructed bracket.

The closest algebraic analogy is dynamical-system modulation.  Khansari-Zadeh and
Billard decompose the original vector field into normal and tangential directions
and multiply them by direction-dependent eigenvalues, with the normal eigenvalue
vanishing at the obstacle boundary \cite{KhansariBillard2012}.  The map
\eqref{eq:intro-frame} uses the same broad normal--tangential idea.  The distinction
is structural: a generic modulation matrix does not define a Poisson tensor.  Here
the modulation is lifted to phase space as a Poisson structure, so the deformed
dynamics remains Hamiltonian in a noncanonical bracket.

There are also geometric approaches that encode forbidden regions by changing a
Riemannian metric.  Region-avoiding metrics, for example, reshape configuration
space so that geodesics avoid specified sets \cite{KleinEtAl2023}.  This supports
the broader principle that safety can be built into geometry rather than appended
to a controller.  The present construction acts at a different level: it modifies
the Poisson tensor, applies to arbitrary Hamiltonians on the resulting phase space,
and is coupled to a Poisson discretization.

\paragraph{Poisson and $b$-Poisson geometry.}
Poisson geometry provides the natural setting for Hamiltonian systems with
degeneracy, symmetry reduction, noncanonical variables, and foliated phase spaces
\cite{Weinstein1983}.  A $b$-Poisson structure is symplectic away from a
distinguished hypersurface and loses rank transversally on it.  Its local normal
form and symplectic foliation are well established
\cite{GuilleminMirandaPires2014,Radko2002}; the $b$-cotangent bundle is likewise
canonically $b$-symplectic \cite{GeudensZambon2021}.  Consequently, the local
bracket $\{b,p_b\}=b$ is not claimed as a new geometric normal form.
What appears not to have been developed systematically in
this literature is their use as an obstacle model: starting from a prescribed
barrier on configuration space, constructing the corresponding tensor on an
ordinary cotangent working domain, and treating sign invariance as the safety
mechanism for arbitrary Hamiltonians.

\paragraph{Poisson integration and exact safety.}
Geometric numerical integration seeks discrete maps that reproduce structural
properties of the continuous system rather than only its trajectories
\cite{HairerLubichWanner2006}.  For general Poisson manifolds, constructions based
on symplectic realizations, local symplectic groupoids, Hamilton--Jacobi equations,
and Lagrangian bisections provide systematic routes to Poisson integrators
\cite{CabreraMartinVaquero2024,Cosserat2022,Karasev1987}.  The K--HJ framework used
here already supplies arbitrary prescribed finite Poisson order; that framework is
an input to the present work, not a new claim of it.  The additional difficulty is
that approximate Poisson preservation does not preserve the component $\{b>0\}$
exactly, while an arbitrary safety projection can destroy the Poisson-order
estimate.  To the best of our knowledge, previous
work does not combine a
Poisson-geometric barrier model with an exactly positive, order-matched endpoint
correction that retains arbitrary prescribed Poisson order.  This compatibility
result is the main discrete contribution of the paper.

\paragraph{Organization.}
The paper is organized as follows.  Section~\ref{sec:background} fixes
notation and background: barriers, boundary neighborhoods, and the safety notions; Poisson
structures, realizations, and Lagrangian bisections; and the jet conventions
behind the two order parameters $n$ and $m$.
Section~\ref{sec:geometry} constructs the barrier-adapted tensor from a
barrier profile, proves that it is a genuine $b$-Poisson structure, and
establishes the continuous safety law $\dot b=\rho(b)\,a_H$.
Section~\ref{sec:khj} recalls the truncated Karasev
realization and the Hamilton--Jacobi map, and defines the two-parameter K--HJ
integrator and its approximation orders.
Section~\ref{sec:discrete-safety} contains the main construction: the exact
comparison in the invariant ideal, the positive logarithmic target, the transverse correction
map realizing it, and the theorems stating exact node safety at unreduced
Poisson order.  Section~\ref{sec:extensions} describes the accepted-step
algorithm and the extension to several disjoint obstacles.
Section~\ref{sec:experiments} reports the numerical experiments, and
Section~\ref{sec:conclusion} concludes.

\section{Notation and preliminaries}
\label{sec:background}

This section collects the definitions and conventions used in the statements
below.  The purpose is not to review Poisson geometry in full, but to make precise
the notions of safety, realization, and approximation order that the main results
combine.

\subsection{Regular barriers, boundary neighborhoods, and safety}

Let $Q$ be a configuration manifold of dimension $d$, let
\begin{equation}
 M=T^*Q,
 \qquad
 \pi_Q:T^*Q\longrightarrow Q,
 \label{eq:phase-space-notation}
\end{equation}
and let $b\colon Q\to\R$ be smooth.

\begin{definition}[Regular barrier and regular boundary neighborhood]
\label{def:regular-barrier}
The function $b$ is a \emph{regular barrier} if $0$ is a regular value, that is,
$\dd b(q)\neq0$ for every $q\in b^{-1}(0)$.  A strip
\begin{equation}
 \mathcal U_\delta=\{q\in Q:|b(q)|<\delta\}
 \label{eq:prelim-collar}
\end{equation}
is a \emph{regular boundary neighborhood} when $\dd b$ has no zeros on
$\mathcal U_\delta$.  By the submersion theorem, $b$ is then a transverse
coordinate locally throughout this neighborhood; no global product structure is implied
unless stated separately.
\end{definition}

We use the notation
\begin{equation}
 \Omega=\{q\in Q:b(q)>0\},
 \quad
 Z_Q=b^{-1}(0),
 \quad
 \Omega_M=\pi_Q^{-1}(\Omega),
 \quad
 \widetilde Z=\pi_Q^{-1}(Z_Q).
 \label{eq:barrier-sets}
\end{equation}
Thus $Z_Q$ is the configuration wall, $\widetilde Z$ its phase-space lift, and
$\Omega_M$ the admissible phase-space region.  We use the same symbol $b$ for the
pullback $b\circ\pi_Q$.  For $0<\delta_-<\delta$, the working domain is
\begin{equation}
 Q_{\delta_-}=\{q\in Q:b(q)>-\delta_-\},
 \qquad
 M_{\delta_-}=T^*Q_{\delta_-}.
 \label{eq:working-domain}
\end{equation}

\begin{definition}[Continuous and node safety]
\label{def:safety}
The safe set $\Omega_M$ is \emph{forward invariant} for a vector field $X$ if
every solution starting in $\Omega_M$ remains there for all forward times for
which it exists.  A one-step map $F\colon D\subseteq M\to M$ is \emph{exactly node-safe} on
its accepted domain $D$ if
\begin{equation}
 F(D\cap\Omega_M)\subseteq\Omega_M.
 \label{eq:node-safety-definition}
\end{equation}
\end{definition}

Given a Riemannian metric $g$ on $Q$, the gradient is characterized by
$g(\nabla^g b,v)=\dd b(v)$.  For each $q$ in a regular boundary neighborhood,
the orthogonal projectors $\PN(q),\PT(q)\colon T_qQ\to T_qQ$ are defined by
\begin{equation}
 \nu(q)=\frac{\nabla^g b(q)}{\lVert\nabla^g b(q)\rVert_g},
 \qquad
 \PN(q)v=g_q(v,\nu(q))\nu(q),
 \qquad
 \PT(q)=\Id_{T_qQ}-\PN(q).
 \label{eq:prelim-projectors}
\end{equation}
Here $v\in T_qQ$, and the images of $\PN(q)$ and $\PT(q)$ are
$\operatorname{span}\{\nabla^g b(q)\}$ and
$\ker\dd b_q=T_q(b^{-1}(b(q)))$, respectively: the normal and tangent
spaces to the level set of $b$ through $q$.
We write $(\bar q,\bar p)$ for canonical cotangent coordinates and $(q,p)$ for
the barrier-adapted variables introduced later.  Thus $(b,y,p_b,p_a)$ denotes a
local barrier-adapted chart, with $p_b$ and $p_a$ the components of the adapted
momentum $p$.
For matrices, $A^{\mathsf T}$ denotes transpose; for bundle maps, $A^*$ denotes
the dual map.

\subsection{Poisson structures, Hamiltonian flows, and Poisson maps}

We first fix the bracket and Hamiltonian sign conventions.

\begin{definition}[Poisson structure and Hamiltonian vector field]
\label{def:poisson-structure}
A \emph{Poisson structure} on $M$ is a bivector
$\Pi\in\Gamma(\wedge^2TM)$ satisfying $[\Pi,\Pi]=0$, where $[\cdot,\cdot]$ is the
Schouten bracket.  Equivalently, the bracket
\begin{equation}
 \pb{f}{g}_\Pi=\Pi(\dd f,\dd g)
 \label{eq:poisson-conventions}
\end{equation}
satisfies the Jacobi identity.  Our sharp-map convention is
\begin{equation}
 \beta\bigl(\Pi^\sharp\alpha\bigr)=\Pi(\beta,\alpha).
 \label{eq:sharp-convention}
\end{equation}
For $H\in C^\infty(M)$, its Hamiltonian vector field is
\begin{equation}
 X_H=\Pi^\sharp(\dd H),
 \qquad
 X_H[f]=\pb{f}{H}_\Pi.
 \label{eq:hamiltonian-convention}
\end{equation}
We denote its local flow by $\Phi_{X_H}^t$; in coordinates,
$\dot x=\Pi(x)\grad H(x)$.  A function $C$ is a Casimir if
$\Pi^\sharp(\dd C)=0$, and the maximal integral manifolds of
$\operatorname{im}\Pi^\sharp$ are the symplectic leaves.
\end{definition}

In the canonical cotangent coordinates $(\bar q,\bar p)$,
\begin{equation}
 \Pi_{\can}=\begin{pmatrix}0&I\\-I&0\end{pmatrix}.
 \label{eq:canonical-tensor}
\end{equation}

\begin{definition}[Poisson map]
\label{def:poisson-map}
A smooth map $F\colon(M,\Pi_M)\to(N,\Pi_N)$ is \emph{Poisson} if
\begin{equation}
 \pb{f\circ F}{g\circ F}_{\Pi_M}
 =\pb{f}{g}_{\Pi_N}\circ F
 \label{eq:poisson-map-bracket}
\end{equation}
for all locally defined $f,g$ on $N$.  In coordinates, this condition reads
\begin{equation}
 DF(x)\Pi_M(x)DF(x)^{\mathsf T}=\Pi_N(F(x)).
 \label{eq:poisson-map-tensor}
\end{equation}
\end{definition}

\subsection{\texorpdfstring{$b$-Poisson}{b-Poisson} structures}

\begin{definition}[$b$-Poisson structure]
\label{def:b-poisson}
On a $2d$-dimensional manifold, a Poisson tensor $\Pi$ is \emph{$b$-Poisson}
(or log-symplectic) if the section $\Pi^{\wedge d}$ is transverse to the zero
section of $\wedge^{2d}TM$.  Its critical set
\begin{equation}
 Z_\Pi=\{x\in M:\Pi^{\wedge d}(x)=0\}
 \label{eq:b-poisson-critical-set}
\end{equation}
is then a hypersurface; $\Pi$ is nondegenerate off $Z_\Pi$ and has rank $2d-2$
on it.
\end{definition}

The $b$-Darboux normal form relevant here is
\begin{equation}
 \Pi
 =b\,\partial_b\wedge\partial_{p_b}
  +\sum_{a=1}^{d-1}\partial_{y^a}\wedge\partial_{p_a},
 \qquad
 \pb{b}{p_b}=b.
 \label{eq:prelim-b-normal-form}
\end{equation}
The underlying $b$-cotangent geometry is classical
\cite{GuilleminMirandaPires2014,Radko2002}.  Here, we express the Poisson tensor
explicitly in terms of the prescribed barrier and Riemannian metric, making
the safe region invariant under every Hamiltonian flow.

\subsection{Symplectic realizations and Lagrangian bisections}

A symplectic manifold $(S,\omega)$ carries the Poisson bracket $\{\; ,\; \}_S$ associated with
its closed, nondegenerate two-form $\omega$.  A submanifold $L\subset S$ is
\emph{Lagrangian} when $\omega|_L=0$ and
$\dim L=\tfrac12\dim S$.

\begin{definition}[Symplectic realization data]
\label{def:realization-data}
A \emph{symplectic realization} of $(M,\Pi)$ is a Poisson submersion
$\alpha\colon(S,\omega)\to(M,\Pi)$.  The local source--target data used here are
\cite{CabreraMartinVaquero2024}
\begin{equation}
 \mathcal R=(S,\omega,\alpha,\beta,\sigma),
 \label{eq:realization-data}
\end{equation}
where $\alpha$ and $\beta$ are submersions, $\alpha$ is Poisson, $\beta$ is
anti-Poisson:
\begin{equation}
  \pb{f\circ\alpha}{g\circ\alpha}_{S}
 =\pb{f}{g}_\Pi\circ\alpha\; ,\qquad\pb{f\circ\beta}{g\circ\beta}_{S}
 =-\pb{f}{g}_\Pi\circ\beta,
 \end{equation}
 and
 \begin{equation}
 (\ker D\alpha)^\omega=\ker D\beta.
 \label{eq:realization-compatibility}
\end{equation}
Here, for a subspace $E\subset T_sS$, its $\omega$-symplectic orthogonal is
defined by \cite{CannasDaSilva2001}
\[
 E^\omega=\{v\in T_sS:\omega_s(v,w)=0\text{ for every }w\in E\}.
\]
The map $\sigma\colon M\to S$ is a common Lagrangian section:
$\alpha\circ\sigma=\beta\circ\sigma=\Id_M$.
\end{definition}

\begin{definition}[Lagrangian bisection and induced map]
\label{def:lagrangian-bisection}
A submanifold $L\subset S$ is a \emph{local bisection} if
$\alpha|_L$ and $\beta|_L$ are local diffeomorphisms.  A Lagrangian local
bisection induces the Poisson diffeomorphism
\begin{equation}
 \varphi_L=\alpha\circ(\beta|_L)^{-1}.
 \label{eq:induced-poisson-map}
\end{equation}
\end{definition}
These conventions agree with the realization framework used in
\cite{CabreraMartinVaquero2024} and with the source solve in Section~\ref{sec:khj}.

\begin{definition}[Approximate realization order]
\label{def:approx-realization}
Let $S\subset T^*M$ be a canonical neighbourhood of the zero section $\sigma(M)=0_M$
and let $\widehat\alpha_\eps\circ\sigma=\Id_M$ with $\epsilon\geq 0$.  The family
$\widehat\alpha_\eps\colon S\to M$ is an \emph{order-$n$ approximate realization}
of $(M,\eps\Pi)$ if, in every coordinate chart,
\begin{equation}
 \pb{\widehat\alpha_\eps^i}{\widehat\alpha_\eps^j}_{\can}
 =\eps\Pi^{ij}(\widehat\alpha_\eps)+\cO(\eps^{n+1})
 \label{eq:approx-realization-definition}
\end{equation}
uniformly on compact subsets.  This definition records the geometric source
approximation; Section~\ref{sec:khj} supplies the target data and Lagrangian graph
from which the numerical map is formed.
\end{definition}

\subsection{Jets, approximation orders, and the two parameters}

The numerical construction exploited here combines two approximations: one of the symplectic
realization and one of the generating function used to advance the dynamics.
We therefore use two parameters, $\epsilon$ and $\tau$.  The realization parameter $\eps$ grades the
Poisson-geometric approximation, while $\tau$ grades the Hamilton--Jacobi
approximation (see \cite{CabreraMartinVaquero2024} for more details).  Their truncation orders are denoted by $n$ and $m$,
respectively.  The physical time is
\begin{equation}
 h=\eps\tau.
 \label{eq:prelim-physical-time}
\end{equation}
They are kept independent in the formal construction.  The numerical
experiments report convergence in $h$ and check the dependence on the chosen
$(\eps,\tau)$ splitting for the implementation used here.

For a parameter-dependent object $A$, its $n$-jet in $\eps$ at zero is the list
of derivatives $\partial_\eps^kA|_{\eps=0}$, $0\leq k\leq n$.  Two families have
the same $n$-jet when all these derivatives agree.  The corresponding Taylor
truncation is
\begin{equation}
 [A(\eps,\tau,x)]_{\leq n}^{\eps}
 =\sum_{k=0}^{n}\frac{\eps^k}{k!}
   \left.\partial_\eps^kA(\eps,\tau,x)\right|_{\eps=0},
 \label{eq:prelim-truncation}
\end{equation}
with $(\tau,x)$ held fixed.  The analogous notation $[A]_{\leq m}^{\tau}$
denotes Taylor truncation in $\tau$ at zero, with $(\eps,x)$ held fixed.

Here $K\Subset M$ means that $K$ is compactly contained in the domain under
consideration.  An interval is \emph{admissible} when the relevant maps and local
inverses are defined throughout it.  For a compact admissible interval $J$ of
$\tau$-values, we use the uniform remainder notation
\begin{equation}
 R_{\eps,\tau}=\cO_{C^k(K),J}(\eps^r)
 \quad\Longleftrightarrow\quad
 \sup_{\tau\in J}\lVert R_{\eps,\tau}\rVert_{C^k(K)}
 \leq C_{K,J}|\eps|^r,
 \label{eq:prelim-uniform-O}
\end{equation}
where the inequality holds for all sufficiently small $|\eps|$ and some
constant $C_{K,J}$ independent of both parameters.  Likewise,
$R_{\eps,\tau}=\cO_{C^k(K),I}(\tau^r)$ is defined by interchanging $\eps$
and $\tau$ and taking the supremum over a compact admissible interval $I$ of
$\eps$-values.  When the interval subscript is omitted, uniformity on the
stated compact interval of the other parameter is understood.
Equivalent norms on a fixed finite coordinate cover give the same order.

\begin{definition}[Geometric and dynamical orders]
\label{def:approximation-orders}
A $C^1$ family $F_{\eps,\tau}$ has \emph{Poisson order $n$ in $\eps$} if
\begin{equation}
 DF_{\eps,\tau}\Pi(DF_{\eps,\tau})^{\mathsf T}
 -\Pi\circ F_{\eps,\tau}=\cO_{C^0(K),J}(\eps^{n+1}).
 \label{eq:prelim-poisson-order}
\end{equation}
It satisfies a \emph{two-parameter local error estimate of orders $(n,m)$} if
\begin{equation}
 F_{\eps,\tau}-\Phi_{X_H}^{\eps\tau}
 =\cO(\eps^{n+1})+\cO(\tau^{m+1})
 \label{eq:prelim-dynamic-order}
\end{equation}
on the stated compact set $K$.  Here the sum notation means
\[
 \bigl\|F_{\eps,\tau}-\Phi_{X_H}^{\eps\tau}\bigr\|_{C^0(K)}
 \leq C_K\bigl(|\eps|^{n+1}+|\tau|^{m+1}\bigr)
\]
throughout a sufficiently small parameter rectangle in the common domain,
with $C_K$ independent of both parameters.  Separate uniform bounds
on the two remainder terms imply this inequality by the triangle inequality.
For a factorized map $\Psi_h$, classical order $r$ means
$\Psi_h-\Phi_{X_H}^h=\cO(h^{r+1})$.  This order must be established for the
chosen factorization $h=\eps\tau$; it does not follow from the two-parameter
estimate alone.  Poisson order and classical order are therefore distinct
properties.
\end{definition}

\section{Barrier-adapted Poisson geometry}
\label{sec:geometry}

\subsection{Regular barriers and the adapted frame}

We first work with $Q\subset\R^d$ and a configuration barrier $b\in C^\infty(Q)$.
The critical hypersurface in phase space is the lift $\widetilde Z$ introduced in
\eqref{eq:barrier-sets}.

\begin{assumption}[Regular boundary neighborhood]
\label{ass:regular-collar}
For some $\delta>0$, the strip $\mathcal U_\delta$ in
\eqref{eq:prelim-collar} is a regular boundary neighborhood in the sense of
Definition~\ref{def:regular-barrier}.
\end{assumption}

The neighbourhood condition is needed because the construction uses the normal
projector throughout a boundary neighborhood, not only on $Z_Q$.  The deformation, and its
localization, enter through one scalar function.

\begin{definition}[Barrier profile]
\label{def:barrier-profile}
Fix $0<\delta_-<\delta_0<\delta_1\leq\delta$, with $\delta_-$ as in
\eqref{eq:working-domain} and $\delta$ the strip parameter in
Assumption~\ref{ass:regular-collar}.  The level $-\delta_-$ bounds the portion
of the obstacle interior included in the working domain.  On the safe side,
$\delta_0$ marks the end of the exact near-wall model, and $\delta_1$ marks
the end of the localization; the transition takes place between these two
levels.  A \emph{barrier profile} is a smooth
function $\rho\colon(-\delta_-,\infty)\to\R$ with
\begin{equation}
 \rho(b)=b\quad(b\leq\delta_0),
 \qquad
 \rho(b)>0\quad(b>0).
 \label{eq:profile-conditions}
\end{equation}
The profile is \emph{localized} if moreover $\rho\equiv1$ for
$b\geq\delta_1$.  To construct a localized profile, first choose a smooth
cutoff $\chi\colon(-\delta_-,\infty)\to[0,1]$ satisfying
\[
 \chi(r)=1\quad(r\leq\delta_0),
 \qquad \chi(r)=0\quad(r\geq\delta_1).
\]
Then set $\rho(r)=(1-\chi(r))+\chi(r)r$.  This interpolates between the
model value $r$ and the undeformed value $1$, and remains positive for $r>0$.
The upper row of Figure~\ref{fig:two-localizations} illustrates these regions
for the localized profile.
\end{definition}

Define
\begin{equation}
{\PN(q)(v)=\frac{db(v)\grad b(q)}{|\grad b(q)|^2}},\qquad
  \PT(q)=I-\PN(q),\qquad
  B(q)=\PT(q)+\rho(b(q))\PN(q).
  \label{eq:projectors-frame}
\end{equation}
Thus $B$ is the identity in tangent to the level sets of $b$ directions and multiplies the normal
direction by $\rho(b)$: by $b$ itself in the region $b\leq\delta_0$, and, for a
localized profile, by $1$ far from the wall.  In the localized case
$B=I+(\rho(b)-1)\PN$ extends by the identity wherever $\rho\equiv1$, so only
the region $b<\delta_1$ ever references the projector; the global model profile $\rho(b)=b$
instead requires $\PN$ to be regular on the whole working domain, as it is for
the circle away from its centre.  In particular,
\begin{equation}
  B^T\grad b=\rho(b)\grad b,\qquad
  \det B=\rho(b),\qquad
  B^{-1}=\PT+\rho(b)^{-1}\PN\quad(\rho(b)\neq0),
  \label{eq:frame-identities}
\end{equation}
and on the working domain $\rho(b)$ vanishes only at $b=0$, where it equals
$b$.

We construct the Poisson tensor by transporting the canonical cotangent geometry through the dual fiber map induced by the adapted frame ($B$). 
\begin{construction}[Poisson Tensor]
\label{con:barrier-bivector}
Begin with the tangent-bundle map
\begin{equation}
 \begin{aligned}
  \mathcal B_b\colon T\mathcal U_\delta&\longrightarrow T\mathcal U_\delta,\\
  (q,v)=(q,v_T+v_N)&\longmapsto
  \bigl(q,v_T+\rho(b(q))v_N\bigr)=\bigl(q,B(q)v\bigr),
 \end{aligned}
 \qquad
 v_T=\PT v,\quad v_N=\PN v.
 \label{eq:tangent-barrier-map}
\end{equation}
For ($b(q)\neq 0$), the linear map ($B(q)$) is invertible. At ($b(q)=0$), its kernel is precisely the normal line, giving the geometric origin of the rank drop in the resulting Poisson tensor. More precisely, let $(\bar q,\bar p)$ be canonical cotangent coordinates and let $(q,p)$ denote
the barrier-adapted variables.  The fiberwise dual of
\eqref{eq:tangent-barrier-map} supplies the momentum transformation.  On
$\{b\neq0\}$, define this map and its inverse by
\begin{equation}
 \begin{aligned}
  \mathcal T_b(\bar q,\bar p)
    &=(q,p)=\bigl(\bar q,B(\bar q)^{\mathsf T}\bar p\bigr),\\
  \Phi_b(q,p)=\mathcal T_b^{-1}(q,p)
    &=(\bar q,\bar p)=\bigl(q,(B(q)^{\mathsf T})^{-1}p\bigr).
 \end{aligned}
  \label{eq:moving-momentum}
\end{equation}
The barrier-adapted tensor is the pullback of the canonical tensor through
$\Phi_b$, or equivalently its push-forward through $\mathcal T_b$:
\[
  \Pi_b:=\Phi_b^*\Pi_{\can}=(\mathcal T_b)_*\Pi_{\can}.
\]
Here the pullback notation is legitimate because $\Phi_b$ is a diffeomorphism
off the wall.  In the adapted variables its coordinate brackets are
\begin{equation}
 \begin{aligned}
  \pb{q^i}{q^j}_b&=0,\\
  \pb{q^i}{p_j}_b&=B^i{}_j(q),\\
  \pb{p_i}{p_j}_b&=C_{ij}(q,p),
 \end{aligned}
 \label{eq:moving-brackets}
\end{equation}
where
\begin{equation}
 C_{ij}(q,p)
 =\Bigl(B^a{}_j(q)\,\partial_a B^k{}_i(q)
       -B^a{}_i(q)\,\partial_a B^k{}_j(q)\Bigr)
   \bigl[(B(q)^{\mathsf T})^{-1}p\bigr]_k,
 \label{eq:momentum-block}
\end{equation}
with $\partial_a=\partial/\partial q^a$ and repeated indices $a,k$ summed
from $1$ to $\dim Q$.  Thus $C(q,p)=(C_{ij}(q,p))$ is the skew-symmetric
matrix of momentum--momentum brackets and depends linearly on $p$.
In the coordinate ordering $(q,p)$, the matrix representing $\Pi_b$ is therefore
\begin{equation}
  \Pi_b(q,p)=
  \begin{pmatrix}
    0&B(q)\\-B(q)^{\mathsf T}&C(q,p)
  \end{pmatrix}.
  \label{eq:poisson-block}
\end{equation}
These expressions are initially defined off the wall.
Theorem~\ref{thm:barrier-poisson} proves that the resulting tensor extends
smoothly across it.
%Here $B$ produces the normal collapse at the wall, while $C$ is the anholonomy
%term generated by the adapted-frame transformation; omitting it generally violates
%the Jacobi identity.
\end{construction}

\subsection{Poisson structure and continuous safety}

The last construction extends to a Riemannian configuration manifold $(Q,g)$.
On a regular boundary neighborhood, replace the Euclidean frame by
\begin{equation}
 P_N^g(v)
 =\frac{g(v,\nabla^g b)}{\lVert\nabla^g b\rVert_g^2}\,\nabla^g b,
 \qquad P_T^g=I-P_N^g,
 \qquad B_g=P_T^g+\rho(b)P_N^g.
 \label{eq:riemannian-frame}
\end{equation}
For a localized profile, extend $B_g$ by the identity outside the boundary neighborhood.
The dual fiber map is
$(\bar q,\bar p)\mapsto(q,p)=(\bar q,B_g(\bar q)^*\bar p)$, which reduces to
\eqref{eq:moving-momentum} in the Euclidean case.  The following theorem
connects the geometry and the dynamics: the normal scaling both produces
the Poisson degeneracy and gives a multiplicative barrier law.
We use the convention $X_H=\Pi_b^\sharp(\dd H)$, so
$X_H(f)=\pb{f}{H}$.

\begin{theorem}[Barrier-adapted Poisson structure and continuous safety]
\label{thm:barrier-poisson}
\label{thm:continuous-safety}
Let $(Q,g)$ be a Riemannian configuration manifold, let $b$ satisfy
Assumption~\ref{ass:regular-collar} on a regular boundary neighborhood, and let
$\rho$ be a barrier profile whose associated frame $B_g$ is defined smoothly
throughout the working domain.  Transport the canonical Poisson
tensor through the dual fiber map associated with $B_g$ on $\{b\neq0\}$.
Then the following statements hold.
\begin{enumerate}[label=\textup{(\roman*)},leftmargin=*]
\item The resulting tensor $\Pi_b$ extends uniquely to a smooth Poisson
tensor on the cotangent working domain.  In the Euclidean construction,
this extends the coefficients $C_{ij}$ in \eqref{eq:momentum-block} and the tensor
\eqref{eq:poisson-block}.  In cotangent coordinates it satisfies
\begin{equation}
  \Pi_b^\sharp(\dd b)=-\rho(b)\sum_i(\partial_i b)\partial_{p_i}.
  \label{eq:adapted-sharp}
\end{equation}
For a localized profile, $\Pi_b=\Pi_{\can}$ wherever $b\geq\delta_1$.

\item In boundary coordinates $(b,y)$ induced by the gradient flow on the plateau
$b\leq\delta_0$, with the induced adapted momenta, the tensor is exactly
\begin{equation}
  \Pi_b^{\mathrm{loc}}
  =b\,\partial_b\wedge\partial_{p_b}
   +\sum_{a=1}^{d-1}\partial_{y^a}\wedge\partial_{p_a},
  \qquad d=\dim Q.
  \label{eq:local-normal-form}
\end{equation}
It is symplectic off $\widetilde Z$, has rank $2d-2$ on $\widetilde Z$,
and is a $b$-Poisson structure with critical hypersurface $\widetilde Z$.

\item Every smooth Hamiltonian for this tensor satisfies
\begin{equation}
 \dot b=\rho(b)\,a_H,
 \qquad a_H(q,p)=\dd b_q\bigl(\partial_p H(q,p)\bigr),
 \label{eq:barrier-law}
\end{equation}
%where the fiber derivative %$\partial_p H(q,p)$ is %canonically a vector in
%$T_qQ$. 
In Euclidean coordinates,
$a_H(q,p)=\grad b(q)^T\grad_p H(q,p)$.  On the plateau, where $\rho(b)=b$,
this law is multiplicative: on every interval $[t_0,t]$ on which the
solution remains there,
\begin{equation}
 b(t)=b(t_0)\exp\!\left(\int_{t_0}^t a_H(x(s))\,\dd s\right).
 \label{eq:barrier-exponential}
\end{equation}
A solution starting with $b(0)>0$ satisfies $b(t)>0$ for as long as it exists
on the working domain and $a_H$ remains locally integrable along it.
\end{enumerate}
\end{theorem}

\begin{proof}
Set $s=b$ and extend coordinates $y$ on a level set along the normalized
gradient flow $\partial_s=\nabla^g b/\lVert\nabla^g b\rVert_g^2$.
The vector $\partial_s$ is normal to the level sets and the vectors
$\partial_{y^a}$ are tangent, so $B_g=\operatorname{diag}(\rho(s),I)$ in
this splitting.  The dual map is therefore
$p_s=\rho(s)\bar p_s$, $p_a=\bar p_a$.  Pushing forward the canonical
bracket gives, for $s\neq0$,
\[
 \Pi_b=\rho(s)\,\partial_s\wedge\partial_{p_s}
       +\sum_{a=1}^{d-1}\partial_{y^a}\wedge\partial_{p_a}.
\]
This expression extends smoothly across $s=0$.  The local extensions agree
on overlaps because they coincide with the intrinsic push-forward on the
dense open set $b\neq0$.  The Jacobiator is smooth and vanishes on that set,
so the extension is Poisson and is unique.  Away from the wall the fiber
map is invertible; for a localized profile it is the identity outside the
boundary neighborhood.  The hypothesis on the frame ensures that this
construction covers the entire working domain.

In particular, in the Euclidean coordinates of
Construction~\ref{con:barrier-bivector}, the extended brackets
$\pb{p_i}{p_j}_b$ are smooth.  The identity
$B_g^*\dd b=\rho(b)\dd b$ gives \eqref{eq:adapted-sharp}.
On the plateau $\rho(s)=s$, which yields \eqref{eq:local-normal-form}.
Its normal block has rank two for $s\neq0$ and vanishes at $s=0$; the
tangential blocks retain rank $2d-2$.  Its top exterior power vanishes
linearly in the regular coordinate $s$, proving the $b$-Poisson assertion.

For the dynamics, the base component of $X_H$ is
$\dot q=B_g\partial_p H$.  In the Euclidean coordinates of
\eqref{eq:poisson-block}, the full equations are
\begin{equation}
  \dot q=B(q)\grad_p H,
  \qquad
  \dot p_i=-B^j{}_i\partial_{q^j}H+C_{ij}\partial_{p_j}H.
  \label{eq:hamilton-equations}
\end{equation}
Applying $\dd b$ to the base equation and using
$B_g^*\dd b=\rho(b)\dd b$ proves \eqref{eq:barrier-law}.
On the plateau, integration gives \eqref{eq:barrier-exponential}.
For sign invariance, $\beta(t)=b(x(t))$ solves
$\dot\beta=\rho(\beta)\alpha(t)$, where $\alpha(t)=a_H(x(t))$ is locally
integrable.  Since $\rho$ is smooth and $\rho(0)=0$, the scalar equation
has unique local solutions, including $\beta\equiv0$.  Uniqueness prevents
a positive solution from reaching zero at a time when the solution
continues to exist.  Thus the safe region is invariant throughout the
working domain.
\end{proof}

\begin{proposition}[Transverse degeneracy]
\label{prop:b-poisson}
With $d=\dim Q$,
\begin{equation}
  \frac1{d!}\Pi_b^{\wedge d}
  =(-1)^{d(d-1)/2}\rho(b(q))\,
  \partial_{q^1}\wedge\cdots\wedge\partial_{q^d}
  \wedge\partial_{p_1}\wedge\cdots\wedge\partial_{p_d}.
  \label{eq:top-wedge}
\end{equation}
Consequently $\Pi_b$ is symplectic on $\{b\neq0\}$, has rank $2d-2$ on
$\widetilde Z$, and is a $b$-Poisson structure with critical hypersurface
$\widetilde Z$.
\end{proposition}

\begin{proof}
The eigenvalues of $B$ are $1$ with multiplicity $d-1$ and $\rho(b)$ in the
normal direction, hence $\det B=\rho(b)$.  For a skew block matrix of the form
$\bigl(\begin{smallmatrix}0&B\\-B^T&C\end{smallmatrix}\bigr)$, its Pfaffian is
$(-1)^{d(d-1)/2}\det B$; the $C$ block cannot contribute to a full pairing because
the upper-left block vanishes.  This proves \eqref{eq:top-wedge}.  On the
working domain $\rho(b)$ vanishes only at $b=0$, where $\rho(b)=b$; since
$\dd b$ is nonzero on $\widetilde Z$, the vanishing is transverse.  The rank
assertion also follows from the local model in
Theorem~\ref{thm:barrier-poisson}.
\end{proof}

\begin{example}[A working domain with one circular obstacle]
\label{ex:circular-working-domain}

Let $a\in\R^2$ and $R>0$ be the centre and effective radius of a circular
obstacle.  Define the barrier
\begin{equation}
  b(q)=\frac12\bigl(|q-a|^2-R^2\bigr),\qquad \grad b=q-a.
  \label{eq:circle-barrier}
\end{equation}
Then $b=0$ is the circle and $b>0$ is its exterior.  Choose the levels of
Definition~\ref{def:barrier-profile} with $\delta_-<R^2/2$, so the working
domain $Q_{\delta_-}=\{b>-\delta_-\}$ excludes the centre.
Let $\chi\colon(-\delta_-,\infty)\to[0,1]$ be a smooth cutoff satisfying
\[
 \chi(s)=1\quad(s\leq\delta_0),\qquad
 \chi(s)=0\quad(s\geq\delta_1),
\]
and set $\rho(s)=1+\chi(s)(s-1)$.
Thus $\rho(b(q))=b(q)$ near the circle and $\rho(b(q))=1$ outside the
boundary neighborhood.

Write $x=q-a$ and $r=|x|$.  Since $r>0$ throughout the working domain,
the normal projector and the barrier-adapted frame are
\begin{equation}
 \PN(q)=\frac{xx^{\mathsf T}}{r^2},\qquad
 B(q)=I+\chi(b(q))(b(q)-1)\PN(q).
 \label{eq:extended-frame}
\end{equation}
For convenience, define the scalar coefficient
\[
 \lambda_{\mathrm{ext}}(q)
 =\frac{\chi(b(q))(b(q)-1)}{r^2}
 =\chi(b(q))\frac{r^2-R^2-2}{2r^2}.
\]
Substituting into \eqref{eq:extended-frame} and \eqref{eq:momentum-block}
gives the two blocks needed to specify the extended tensor:
\begin{equation}
 \begin{aligned}
  B(q)
   &=\begin{pmatrix}
      1+\lambda_{\mathrm{ext}}x_1^2
        &\lambda_{\mathrm{ext}}x_1x_2\\
      \lambda_{\mathrm{ext}}x_1x_2
        &1+\lambda_{\mathrm{ext}}x_2^2
     \end{pmatrix},\\[3pt]
  C(q,p)
   &=\begin{pmatrix}
      0&c(q,p)\\-c(q,p)&0
     \end{pmatrix},
  \qquad
  c(q,p)=-\lambda_{\mathrm{ext}}(p_1x_2-p_2x_1).
 \end{aligned}
 \label{eq:circle-blocks}
\end{equation}
Consequently, in the coordinate order $(q_1,q_2,p_1,p_2)$, the Poisson tensor is
\begin{equation}
 \Pi_b(q,p)=
 \begin{pmatrix}
  0&0&B_{11}&B_{12}\\
  0&0&B_{12}&B_{22}\\
  -B_{11}&-B_{12}&0&c\\
  -B_{12}&-B_{22}&-c&0
 \end{pmatrix},
 \label{eq:circle-poisson-tensor}
\end{equation}
where $B_{ij}$ and $c$ are given in \eqref{eq:circle-blocks}.
By Theorem~\ref{thm:barrier-poisson}, this is a smooth Poisson tensor on
$M_{\delta_-}$ whose only rank loss occurs at $r=R$.
Where $\chi(b(q))=1$, the profile satisfies $\rho(b(q))=b(q)$ and the
barrier law is exactly multiplicative.  Where $\chi(b(q))=0$, one has
$B=I$, $C=0$, and hence $\Pi_b=\Pi_{\can}$.  For $R=1$
and the global model profile ($\chi\equiv1$, so
$\lambda_{\mathrm{ext}}=(b-1)/r^2$ everywhere),
\eqref{eq:circle-poisson-tensor} is the tensor used in
Section~\ref{sec:experiments}.
\end{example}

\section{Finite-order Poisson integration}
\label{sec:khj}

We now work on a general Poisson manifold $(M,\Pi)$ and later take
$\Pi=\Pi_b$.  Following the conventions of Section~\ref{sec:background}, the
realization parameter $\eps$ organizes the geometric approximation, the
Hamilton--Jacobi variable $\tau$ organizes the generating function, and their
product $h=\eps\tau$ is the physical time advanced by the map.

\subsection{Truncated Karasev realization}

In local coordinates $(x,p)$ on $T^*M$, consider the flat Poisson spray
\begin{equation}
  V=-\Pi^{ij}(x)p_i\partial_{x^j}.
  \label{eq:flat-spray}
\end{equation}
The order-$n$ flow average of the base coordinates is
\begin{equation}
  \widehat\varphi_{\eps}^{[n],i}(x,p)
  =\sum_{k=0}^{n}\frac{\eps^k}{(k+1)!}V^k[x^i].
  \label{eq:flow-average}
\end{equation}
Its formal local inverse in the base variable defines the truncated realization map
$\widehat\alpha_\eps^{[n]}$ through
\begin{equation}
 \widehat\varphi_\eps^{[n]}
 \bigl(\widehat\alpha_\eps^{[n]}(x,p),p\bigr)=x
 \quad\bmod \eps^{n+1}.
 \label{eq:alpha-inverse}
\end{equation}
We suppress the superscript $[n]$ when the order is fixed and put
\begin{equation}
  \widehat\beta_\eps(x,p)=\widehat\alpha_\eps(x,-p).
  \label{eq:beta-map}
\end{equation}
The construction is an order-$n$ approximate realization in the sense of
Definition~\ref{def:approx-realization}; explicitly,
\begin{equation}
 \pb{\widehat\alpha_\eps^i}{\widehat\alpha_\eps^j}_{\can}
 =\eps\Pi^{ij}(\widehat\alpha_\eps)+\cO(\eps^{n+1}).
 \label{eq:approx-realization}
\end{equation}
See \cite{CabreraMartinVaquero2024} for the coordinate-free framework and its
relation to local symplectic groupoids.

\subsection{Hamilton--Jacobi map}
\label{ssec:hj-map}

For $H\in C^\infty(M)$, let $S_{\eps,\tau}$ solve the Hamilton--Jacobi equation
\begin{equation}
  \partial_\tau S_{\eps,\tau}
  =-H\!\left(\widehat\alpha_\eps
       (x,\dd S_{\eps,\tau}(x))\right),
  \qquad S_{\eps,0}=0.
  \label{eq:HJ-equation}
\end{equation}
The sign is chosen for the convention $X_H(f)=\pb{f}{H}$ used in this paper.
Following the truncation procedure in
\cite[Section~4.2]{CabreraMartinVaquero2024}, for $m\geq1$ we define
\begin{equation}
 S_{\eps,\tau}^{[m]}(x)
 :=\sum_{j=1}^{m}\frac{\tau^j}{j!}
 \left.\partial_t^j S_{\eps,t}(x)\right|_{t=0}.
 \label{eq:hj-taylor-polynomial}
\end{equation}
The derivatives are obtained recursively by differentiating
\eqref{eq:HJ-equation} at $\tau=0$, with $\eps$ and the realization order $n$
held fixed; the constant term vanishes because $S_{\eps,0}=0$.
The numerical step is obtained from this generating function in three stages.

\emph{First, form the Lagrangian graph.}
The computed polynomial determines the exact one-form
$\dd S_{\eps,\tau}^{[m]}$ and the graph parameterization
\[
 \ell_{\eps,\tau}(\widehat x)
 =\bigl(\widehat x,\dd S_{\eps,\tau}^{[m]}(\widehat x)\bigr).
\]
The variable $\widehat x$ is a base coordinate on this graph; it is not yet
the initial or final state of the numerical step.

\emph{Second, lift the initial state to the graph.}
For a given state $x_k$, choose the graph point whose image under the source
restriction $\widehat\beta_\eps\circ\ell_{\eps,\tau}$ is $x_k$.  This
requires solving
\begin{equation}
 \widehat\beta_\eps
 \bigl(\widehat x,\dd S_{\eps,\tau}^{[m]}(\widehat x)\bigr)=x_k.
 \label{eq:source-solve}
\end{equation}
At $\tau=0$ the graph is the zero section, so the source equation has
$\widehat x=x_k$ and its Jacobian with respect to $\widehat x$ is the identity.
For sufficiently small $|\tau|$, the implicit-function theorem therefore gives
a unique local solution near $x_k$, depending smoothly on $(\eps,\tau,x_k)$.
We use this solution to define the numerical map.

\emph{Third, evaluate the endpoint.}
Apply $\widehat\alpha_\eps$ to the same graph point:
\begin{equation}
 F_{\eps,\tau}^{[n,m]}(x_k)
 =\widehat\alpha_\eps
 \bigl(\widehat x,\dd S_{\eps,\tau}^{[m]}(\widehat x)\bigr).
 \label{eq:raw-map}
\end{equation}
Thus the raw K--HJ map is the composition
\[
 F_{\eps,\tau}^{[n,m]}
 =(\widehat\alpha_\eps\circ\ell_{\eps,\tau})
  \circ(\widehat\beta_\eps\circ\ell_{\eps,\tau})^{-1}
\]
on its local domain.  The source equation is solved as an actual local
implicit equation in the theory and in the experiments reported below.  This
solve is distinct from the formal inversion used to construct
$\widehat\alpha_\eps$ in \eqref{eq:alpha-inverse}.  Replacing the source
solve by a separately truncated inverse gives a different map unless that
truncation preserves every claimed jet.

The following proposition is an input from Cabrera, Mart\'in de Diego, and
Vaquero~\cite[Theorems~7--8 and Section~4.2]{CabreraMartinVaquero2024}, restated
in the notation and sign convention of this paper.

\begin{proposition}[K--HJ approximation orders]
\label{prop:khj-orders}
Let the Karasev realization be truncated at order $n$ in $\eps$, and let
$S_{\eps,\tau}^{[m]}$ be the order-$m$ HJ approximation.  Suppose that its graph
is a Lagrangian local bisection and that \eqref{eq:source-solve} is solved using
the local inverse described above.  Then, on every compact subset $K$ of its domain,
the map \eqref{eq:raw-map} satisfies
\begin{equation}
 \bigl\|DF_{\eps,\tau}^{[n,m]}\Pi
   (DF_{\eps,\tau}^{[n,m]})^{\mathsf T}
   -\Pi\circ F_{\eps,\tau}^{[n,m]}\bigr\|_{C^0(K)}
 =\cO(\eps^{n+1}).
 \label{eq:raw-defect-eps}
\end{equation}
For every Casimir $C$ of $\Pi$, one likewise has
$\|C\circ F_{\eps,\tau}^{[n,m]}-C\|_{C^0(K)}=\cO(\eps^{n+1})$.

If, in addition, the order-$n$ realization data and the order-$m$ HJ graph
satisfy the exact/truncated comparison hypotheses of the cited realization
theorem, then
\begin{equation}
 \bigl\|F_{\eps,\tau}^{[n,m]}-\Phi_{X_H}^{\eps\tau}\bigr\|_{C^0(K)}
 =\cO(\eps^{n+1})+\cO(\tau^{m+1}).
 \label{eq:raw-dynamic-eps}
\end{equation}
Here $\Phi_{X_H}^{\eps\tau}$ denotes the local flow of the Hamiltonian vector
field $X_H$, evaluated at the physical time $h=\eps\tau$.
Thus the raw method has Poisson order $n$ in $\eps$ and satisfies a
two-parameter local error estimate of orders $(n,m)$ in the sense of
Definition~\ref{def:approximation-orders}.
\end{proposition}

\begin{proof}
The Poisson and Casimir estimates are the specialization of Theorem~7 in
\cite{CabreraMartinVaquero2024} to the truncated Karasev realization.  The
dynamical estimate follows from Theorem~8 and the K--HJ construction in
Section~4.2 of that paper.  Their HJ parameter is denoted by $\tau$ here, so
their physical time becomes $\eps\tau$.
\end{proof}

\section{Exact discrete safety}
\label{sec:discrete-safety}

The continuous construction makes the safe region invariant under Hamiltonian
flows of $\Pi_b$.  The numerical method of Section~\ref{sec:khj} approximates
this geometry to a prescribed order, but this alone does not guarantee safety:
near the wall, an additive endpoint error can change the sign of the barrier.
Our goal in this section is to modify the numerical endpoint so that every
accepted step starting in the safe region remains there, while retaining the
prescribed Poisson order.

We work on the barrier-adapted manifold $(M,\Pi_b)$ and denote the numerical
map \eqref{eq:raw-map} of Section~\ref{sec:khj} by $F_{\eps,\tau}$.
Its failure to preserve $\Pi_b$ is $\cO(\eps^{n+1})$, corresponding to
Poisson order $n$.  This leaves room to modify the method at the first neglected
order.  Specifically, a perturbation of size $\cO(\eps^{n+1})$ in $C^1$
preserves the same Poisson-order estimate: the Poisson condition depends on the
map and its first derivative, so changing both by this amount changes its
residual by at most the same order.

The discrete redesign uses this freedom to enforce exact node safety.
Guided by the continuous multiplicative barrier law
\eqref{eq:barrier-exponential}, we construct a positive target for the barrier
value and correct the numerical endpoint to attain it.  The main task of this
section is therefore to construct a perturbation that enforces exact node
safety while remaining $\cO(\eps^{n+1})$ in $C^1$, on the local domains
specified below.  We give this construction and prove that its size remains
controlled uniformly up to the wall, so the corrected method retains the
prescribed Poisson order.

The corrected map must therefore satisfy two requirements:
\[
 b(F_{\eps,\tau}^{\safe}(x))>0\quad\text{when }b(x)>0,
 \qquad
 F_{\eps,\tau}^{\safe}-F_{\eps,\tau}
   =\cO_{C^1}(\eps^{n+1}).
\]
The construction has three conceptual steps:
\begin{enumerate}[leftmargin=2.2em]
\item \emph{Exact comparison and multiplier extraction.}
Compare $F_{\eps,\tau}$ with a nearby exact Poisson map $G_{\eps,\tau}$.  Because
the exact map preserves the wall, it changes the barrier by a smooth positive
multiplier.  The shared $\eps$-jets determine the first $n$ coefficients of the
raw barrier multiplier, even at $b=0$, where the quotient
$b\circ F_{\eps,\tau}/b$ is not directly defined.

\item \emph{Positive barrier target.}
Truncate the logarithm of this multiplier and exponentiate it without
re-expanding.  The resulting barrier target is positive exactly and agrees with
the raw barrier value through order $n$.

\item \emph{Transverse correction.}
Use a transverse correction map to move the raw endpoint to the positive target.
\end{enumerate}
The technical work below makes the first step smooth at the wall and proves that
the final correction is $\cO(\eps^{n+1})$ in $C^1$.

\subsection{Exact comparison and the invariant ideal}

Let $\alpha_\eps,\beta_\eps$ be the smooth exact Karasev realization maps
corresponding to the truncations in Section~\ref{sec:khj}
\cite{CabreraMartinVaquero2024}.  Using the same computed graph
$\ell_{\eps,\tau}(\widehat x)
=(\widehat x,\dd S_{\eps,\tau}^{[m]}(\widehat x))$, define
\[
 F_{\eps,\tau}
 =(\widehat\alpha_\eps\circ\ell_{\eps,\tau})
  \circ(\widehat\beta_\eps\circ\ell_{\eps,\tau})^{-1},
 \qquad
 G_{\eps,\tau}
 =(\alpha_\eps\circ\ell_{\eps,\tau})
  \circ(\beta_\eps\circ\ell_{\eps,\tau})^{-1}.
\]
The inverses here are local inverses of the source maps restricted to the graph.
Both source restrictions reduce to the identity at $\eps=0$, so the
parameter-dependent inverse-function theorem gives unique smooth local inverses
for sufficiently small $|\eps|$, uniformly on compact state sets and compact
admissible intervals of $\tau$.  All subsequent comparisons are made on compact
subsets of a common open neighborhood where these inverses are defined.
For the truncated source, uniqueness identifies this inverse with the local
solution used in Section~\ref{ssec:hj-map}.
The comparator $G_{\eps,\tau}$ is exactly Poisson, but generally differs from
the exact Hamiltonian flow: it still uses the computed HJ polynomial.

\begin{proposition}[Smooth exact/truncated comparison]
\label{prop:smooth-comparison}
Let $K\Subset M$ and let $J$ be a compact admissible interval of HJ times.
Work on common open domains where the smooth realization maps and the computed
graph are defined for parameters near $\{0\}\times J$.  Use the local source
inverses described above, defined on a common neighborhood of $K$.  Suppose
that the relevant graph points, source solutions, and target evaluations remain
in compact subsets of these domains.  Then, for sufficiently small $|\eps|$,
$G_{\eps,\tau}$ is an exact Poisson local diffeomorphism,
$F_{0,\tau}=G_{0,\tau}=\Id$, and
\begin{equation}
 \sup_{\tau\in J}
 \|F_{\eps,\tau}-G_{\eps,\tau}\|_{C^1(K)}
 \leq C_{K,J}|\eps|^{n+1}.
 \label{eq:comparison-bound}
\end{equation}
The matching jets follow from this estimate and smoothness:
\begin{equation}
 \left.\partial_\eps^j(F_{\eps,\tau}-G_{\eps,\tau})\right|_{\eps=0}=0,
 \qquad 0\leq j\leq n,
 \label{eq:comparison-jets}
\end{equation}
uniformly for $\tau\in J$; they are not an additional hypothesis.
\end{proposition}

\begin{proof}
The exact Karasev maps are smooth, and the formal inversion in
\eqref{eq:alpha-inverse} computes their Taylor coefficients through degree $n$.
Indeed, differentiating the exact defining identity at $\eps=0$ determines
these coefficients by the same recursion, since its Jacobian there is the
identity.  Finite-order Taylor expansion therefore gives
\[
 \widehat\alpha_\eps-\alpha_\eps=\eps^{n+1}A_\eps,
 \qquad
 \widehat\beta_\eps-\beta_\eps=\eps^{n+1}B_\eps,
\]
with smooth local remainders.  Composition with the common smooth graph preserves
this factorization.  In particular, writing
$f_{\eps,\tau}=\beta_\eps\circ\ell_{\eps,\tau}$ and
$\widehat f_{\eps,\tau}=\widehat\beta_\eps\circ\ell_{\eps,\tau}$, we have
$\widehat f=f+\eps^{n+1}r$ with $r$ smooth.

The local inverses depend smoothly on the parameters.  To see directly that
inversion preserves the factor
$\eps^{n+1}$, suppress the parameters and put $y=f^{-1}(x)$.  Then, by the Fundamental Theorem of Calculus,
$\widehat f(y)=x+\eps^{n+1}r(y)$, so
\[
 f^{-1}(x)-\widehat f^{-1}(x)
 =\eps^{n+1}\int_0^1
 D\widehat f^{-1}\!\left(x+t\eps^{n+1}r(y)\right)r(y)\,\dd t.
\]
After shrinking the local domains, the segment in this formula stays in the
inverse domain.  The integral is smooth in $(\eps,\tau,x)$, including at
$\eps=0$.  Composing these inverses with the corresponding target maps yields
\[
 F_{\eps,\tau}-G_{\eps,\tau}=\eps^{n+1}R(\eps,\tau,x)
\]
with $R$ smooth.  On the fixed compact parameter--state sets, both $R$ and
$D_xR$ are bounded, proving \eqref{eq:comparison-bound}.  The factorization
also proves \eqref{eq:comparison-jets}; conversely, vanishing jets and the
integral Taylor remainder give the same bound.  No convergence of an infinite
Taylor series is required.

Finally, at $\eps=0$ the exact and truncated realization maps send $(x,p)$ to
$x$, so their source and target restrictions to the graph are the identity.
For small $|\eps|$ these restrictions are local diffeomorphisms, uniformly on
the chosen compact sets.  Since the graph of $\dd S_{\eps,\tau}^{[m]}$ is
Lagrangian, it is then a local Lagrangian bisection for the exact realization
data.  Thus $G_{\eps,\tau}$ is Poisson for $\eps\Pi_b$, and hence for $\Pi_b$
when $\eps\ne0$; at $\eps=0$ it is the identity.  This is the exact comparator
used in the geometric-order argument of \cite{CabreraMartinVaquero2024}.
The HJ truncation introduces no separate $\cO(\tau^{m+1})$ term in $F-G$,
because both maps use the same graph.  Such a term belongs to the comparison
with the Hamiltonian flow in \eqref{eq:raw-dynamic-eps}.
\end{proof}

\begin{figure}[htbp]
\centering
\begin{tikzpicture}[
  x=1cm,
  y=1cm,
  >=Latex,
  font=\small,
  panel/.style={
    draw=black!38,
    rounded corners=2.5pt,
    line width=0.65pt
  },
  process/.style={-Latex,line width=0.85pt,draw=black!58},
  exactdot/.style={circle,fill=green!52!black,draw=green!25!black,
                   line width=0.5pt,inner sep=2.5pt},
  rawdot/.style={circle,fill=orange!85!black,draw=orange!55!black,
                 line width=0.5pt,inner sep=2.5pt},
  safedot/.style={circle,fill=teal!70!black,draw=teal!45!black,
                  line width=0.5pt,inner sep=2.5pt},
  smalllabel/.style={font=\scriptsize,fill=white,inner sep=1.2pt}
]

% The three panels share the same schematic barrier coordinate.
\foreach \xbase in {0,4.7,9.4}{
  \fill[green!10] (\xbase+0.03,2.22) rectangle (\xbase+4.07,3.72);
  \fill[red!7]    (\xbase+0.03,1.17) rectangle (\xbase+4.07,2.22);
  \draw[panel] (\xbase,0) rectangle +(4.1,3.75);
  \draw[black!65,line width=0.75pt]
    (\xbase+0.03,2.22) -- (\xbase+4.07,2.22);
}

\node[font=\bfseries] at (2.05,3.43) {Exact comparison};
\node[font=\bfseries] at (6.75,3.43) {Raw truncation};
\node[font=\bfseries] at (11.45,3.43) {Safe correction};

\node[font=\scriptsize,text=green!35!black,anchor=west]
  at (0.20,2.48) {safe side $b>0$};
\node[font=\scriptsize,text=red!55!black,anchor=west]
  at (0.20,1.48) {unsafe side $b<0$};
\node[smalllabel,anchor=east] at (4.00,2.22) {$b=0$};
\node[smalllabel,anchor=east] at (8.70,2.22) {$b=0$};
\node[smalllabel,anchor=east] at (13.40,2.22) {$b=0$};

% Exact endpoint: necessarily above the wall.
\node[exactdot] (gdot) at (2.05,2.72) {};
\node[font=\scriptsize,anchor=south] at (2.05,2.82)
  {$G_{\eps,\tau}(x)$};
\node[align=center] at (2.05,0.58)
  {$b\circ G_{\eps,\tau}=u_{\eps,\tau}b$\\[-1pt]
   $u_{\eps,\tau}>0$};

% Truncation: the omitted-order discrepancy may straddle the wall.
\node[exactdot,fill=white] (gghost) at (6.30,2.67) {};
\node[rawdot] (fdot) at (6.30,1.82) {};
\draw[<->,dashed,line width=0.75pt,draw=orange!78!black]
  (gghost) -- node[smalllabel,right] {$\cO(\eps^{n+1})$} (fdot);
\node[font=\scriptsize,anchor=west] at (6.48,2.67) {exact};
\node[font=\scriptsize,anchor=west,text=orange!70!black]
  at (6.48,1.82) {raw};
\node[align=center] at (6.75,0.58)
  {$b\circ F_{\eps,\tau}=u_{\eps,\tau}b+R_{\eps,\tau}$\\[-1pt]
   $R_{\eps,\tau}=\cO_{C^1}(\eps^{n+1})$};

% Correction: return above the wall, but not necessarily to the exact endpoint.
\node[rawdot] (fghost) at (10.45,1.82) {};
\node[exactdot,fill=white] (gref) at (10.45,2.72) {};
\node[safedot] (fsdot) at (11.62,2.52) {};
\draw[<->,dashed,line width=0.75pt,draw=orange!78!black]
  (gref) -- (fghost);
\draw[-Latex,line width=0.9pt,draw=teal!65!black]
  (fghost) -- node[smalllabel,right] {$\cO(\eps^{n+1})$} (fsdot);
\draw[densely dotted,line width=0.75pt,draw=violet!70!black]
  (gref) -- (fsdot);
\node[font=\scriptsize,anchor=east] at (10.27,2.72) {exact};
\node[font=\scriptsize,anchor=east,text=orange!70!black]
  at (10.27,1.82) {raw};
\node[font=\scriptsize,anchor=west,text=teal!55!black]
  at (11.80,2.52) {corrected};
\node[align=center] at (11.45,0.58)
  {$b\circ F^{\safe}_{\eps,\tau}>0$\\[-1pt]
   $F^{\safe}_{\eps,\tau}-F_{\eps,\tau}
     =\cO_{C^1}(\eps^{n+1})$};

\draw[process] (4.13,3.03) --
  node[smalllabel,above] {truncate} (4.67,3.03);
\draw[process] (8.83,3.03) --
  node[smalllabel,above] {correct} (9.37,3.03);

\node[
  draw=violet!45!black,
  fill=violet!4,
  rounded corners=2pt,
  line width=0.55pt,
  text width=12.8cm,
  align=center,
  inner sep=4pt
] at (6.75,-0.48) {An $\cO(\eps^{n+1})$ correction leaves the first $n$
coefficients---and therefore the order-$n$ Poisson estimate---unchanged.};

\end{tikzpicture}
\caption{Why a neglected-order correction is sufficient.  The exact
near-identity Poisson comparator stays on the safe side.  Its truncation differs
only at order $\eps^{n+1}$, but that small discrepancy can change the sign of
$b$ when the endpoint lies close to the wall.  A correction of the same order
restores exact accepted-node safety without changing any retained geometric
coefficient.  The corrected endpoint need not coincide with the exact comparator;
it is only $\cO_{C^1}(\eps^{n+1})$-close to it.  Vertical separations are
schematic.}
\label{fig:neglected-order-correction}
\end{figure}
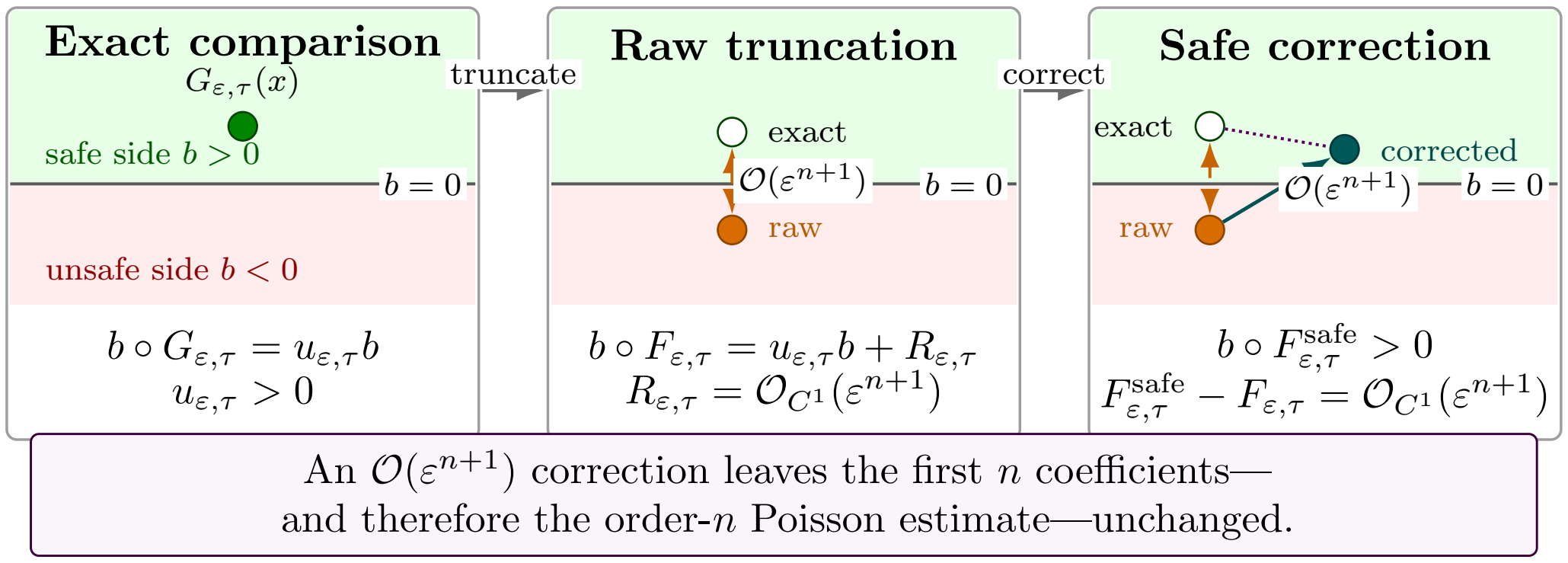

The exact comparator now supplies the multiplier needed for the safety target.
Since a Poisson local diffeomorphism preserves rank, $G_{\eps,\tau}$ preserves
$\widetilde Z$.  Regularity of $b$ therefore gives a smooth factorization
\[
 b\circ G_{\eps,\tau}=u_{\eps,\tau}b,
 \qquad u_{0,\tau}=1.
\]
We call $u_{\eps,\tau}$ the \emph{barrier multiplier}.  It is positive for
small $|\eps|$ on the chosen compact sets.  Proposition~\ref{prop:smooth-comparison}
then gives
\[
 b\circ F_{\eps,\tau}=u_{\eps,\tau}b+\cO_{C^1}(\eps^{n+1}).
\]
The additive remainder can change the sign near the wall.  Our positive target
will match the retained multiplier coefficients and remove this loss of safety
by a correction of the same order, as illustrated in
Figure~\ref{fig:neglected-order-correction}.  The next lemma establishes the
smooth factorization and identifies those coefficients through the wall.

\begin{lemma}[Invariant-ideal factorization]
\label{lem:invariant-ideal}
In the setting of Proposition~\ref{prop:smooth-comparison}, after reducing the parameter neighbourhood
if necessary, there is a smooth positive function $u_{\eps,\tau}$ such that
\begin{equation}
  b\circ G_{\eps,\tau}=u_{\eps,\tau}b,
  \qquad u_{0,\tau}=1\quad(\tau\in J),
  \label{eq:exact-ideal}
\end{equation}
and
\begin{equation}
  b\circ F_{\eps,\tau}
  =u_{\eps,\tau}b+R_{\eps,\tau},
  \qquad
  \|R_{\eps,\tau}\|_{C^1(K)}=\cO(\eps^{n+1})
  \label{eq:approx-ideal}
\end{equation}
uniformly for $\tau\in J$.  Consequently, the first $n$ coefficients in
\begin{equation}
 \frac{b(F_{\eps,\tau}(x))}{b(x)}
 =1+\sum_{j=1}^n\eps^jc_j(x,\tau)+\cO(\eps^{n+1}),\qquad b(x)\neq0,
 \label{eq:barrier-ratio}
\end{equation}
extend smoothly through $\widetilde Z$ and satisfy
\begin{equation}
 c_j(x,\tau)=\frac1{j!}
 \left.\partial_\eps^ju_{\eps,\tau}(x)\right|_{\eps=0},
 \qquad 1\leq j\leq n.
 \label{eq:ratio-coefficients}
\end{equation}
The remainder in \eqref{eq:barrier-ratio} is taken on compact subsets of
$\{b\ne0\}$; the full quotient need not extend smoothly through the wall.
\end{lemma}

\begin{proof}
An exact Poisson local diffeomorphism preserves the rank stratification.  Since
$G_{\eps,\tau}$ is near the identity, it preserves the local component of
$\widetilde Z$.  Hence $b\circ G_{\eps,\tau}$ vanishes on $\widetilde Z$.  The parameter-dependent
Hadamard lemma yields \eqref{eq:exact-ideal}; in coordinates $(s,y)$ adapted to the boundary with
$s=b$, one may take
\[
 u_{\eps,\tau}(s,y)=\int_0^1
 \partial_s(b\circ G_{\eps,\tau})(ts,y)\,\dd t.
\]
Because $u_{0,\tau}=1$, compactness makes $u_{\eps,\tau}$ positive for small
$|\eps|$.  Composing \eqref{eq:comparison-bound} with the smooth function $b$
gives \eqref{eq:approx-ideal}.  Finally, the jet equality
\eqref{eq:comparison-jets} identifies the first $n$ coefficients in
\eqref{eq:barrier-ratio} with the smooth derivatives
\eqref{eq:ratio-coefficients}.  No division by $b$ is used to define their
extension on $\widetilde Z$.
\end{proof}

\subsection{Positive logarithmic target}

Lemma~\ref{lem:invariant-ideal} supplies the smooth multiplier coefficients
needed to choose the safe landing level.  Keeping their polynomial sum alone
would not guarantee positivity.  Instead, we retain its logarithm to the same
order and exponentiate the result, producing a positive value without changing
the retained coefficients.

\begin{definition}[Positive logarithmic target]
\label{def:positive-log-target}
Using the coefficients $c_j$ in \eqref{eq:ratio-coefficients} and the
truncation convention \eqref{eq:prelim-truncation}, define
\begin{align}
 U_n(x,\eps,\tau)
 &=1+\sum_{j=1}^{n}\eps^jc_j(x,\tau),
 \label{eq:Un}\\
 L_n(x,\eps,\tau)
 &=\left[\log U_n(x,\eps,\tau)\right]_{\leq n}^{\eps},
 \label{eq:Ln}\\
 b_{\safe}(x,\eps,\tau)
 &=b(x)\exp L_n(x,\eps,\tau).
 \label{eq:bsafe}
\end{align}
The logarithm in \eqref{eq:Ln} is formal: its coefficients at $\eps=0$ are
computed before the parameters are evaluated.  It is not the numerical logarithm
of $U_n$, which might be negative on a failed raw step.  The exponential in
\eqref{eq:bsafe} is evaluated without re-expansion.  For a safe initial
state $x$, the desired landing level set is
\[
 \{y\in M:b(y)=b_{\safe}(x,\eps,\tau)\}.
\]
The transverse correction construction below determines when this level can be
reached from the raw endpoint within the correction domain.
\end{definition}

\begin{proposition}[Positive, order-matched barrier target]
\label{prop:safe-target}
For every $x$ with $b(x)>0$,
\begin{equation}
  b_{\safe}(x,\eps,\tau)>0
  \label{eq:target-positive}
\end{equation}
whenever the retained coefficients are defined.  This positivity is algebraic.
In the setting of Proposition~\ref{prop:smooth-comparison},
\begin{equation}
 \sup_{\tau\in J}
 \|b_{\safe}(\cdot,\eps,\tau)-b\circ F_{\eps,\tau}\|_{C^1(K)}
 =\cO(\eps^{n+1}),
 \label{eq:target-order}
\end{equation}
with a constant uniform as $K$ approaches or crosses $\widetilde Z$.
\end{proposition}

\begin{proof}
Positivity follows immediately from $b(x)>0$ and positivity of the exponential.
For the order statement, Lemma~\ref{lem:invariant-ideal} gives
\[
 u_{\eps,\tau}=U_n+\cO(\eps^{n+1})
 \quad\hbox{in }C^1(K).
\]
Since $u_{0,\tau}=1$, its logarithm is smooth for small $\eps$, and
\[
 L_n=\log u_{\eps,\tau}+\cO(\eps^{n+1}),\qquad
 e^{L_n}=u_{\eps,\tau}+\cO(\eps^{n+1}).
\]
Multiplication by $b$ and \eqref{eq:approx-ideal} yield
\eqref{eq:target-order}.  This final argument never divides by $b$, which gives
uniformity at the wall.
\end{proof}

If the safety truncation retained degrees only through $r-1$, the correction
would start at $\eps^r$.  With the notation of this paper it retains degrees
through $n$, so its first neglected order is $\eps^{n+1}$; the HJ order $m$ is a
different index.

\subsection{Realizing the target by a transverse correction map}

The construction of the preceding subsection produces a positive target value for
the barrier, but not yet a point of phase space having that value.  Starting from
the raw endpoint $y$, the geometric task is therefore to move it to the safe level
set $b^{-1}(\beta)$ for some prescribed $\beta>0$.  Suppose first that a
transverse vector field $\nu$ with $\dd b(\nu)=1$ has a known or easily evaluated
local flow $\varphi_s^\nu$.  Then
\[
 \frac{\dd}{\dd s}b(\varphi_s^\nu(y))=1,
 \qquad
 b(\varphi_s^\nu(y))=b(y)+s.
\]
Consequently, the choice $s=\beta-b(y)$ moves $y$ exactly to
$b^{-1}(\beta)$, whenever the required flow segment remains in the boundary neighborhood.  This
auxiliary motion constructs the corrected endpoint; it is not interpreted as a
physical trajectory.  The following definition isolates precisely the property of
the flow that is needed.

\begin{definition}[Barrier-compatible correction map]
\label{def:collar-map}
A barrier-compatible correction map is a smooth local map
\[
 \mathfrak R\colon\mathcal V\subset M\times\R\longrightarrow M
\]
where $\mathcal V$ is an open neighbourhood of the relevant points $(y,0)$,
including those with $y\in\widetilde Z$.  The map satisfies, whenever
$(y,s)\in\mathcal V$,
\begin{equation}
 \mathfrak R(y,0)=y,
 \qquad
 b(\mathfrak R(y,s))=b(y)+s.
 \label{eq:collar-map-property}
\end{equation}
\end{definition}

Such a map always exists locally under Assumption~\ref{ass:regular-collar}.
Choose a transverse vector field $\nu$ satisfying $\dd b(\nu)=1$---for example,
the normalized gradient with respect to an auxiliary metric---and set
$\mathfrak R(y,s)=\varphi_s^\nu(y)$.  Compact subsets of the boundary neighborhood admit a
uniform flow interval.  An implementation need not integrate a second dynamical
system: in coordinates adapted to the boundary the map is simply
$(b,y_{\mathrm{tan}})\mapsto(b+s,y_{\mathrm{tan}})$, and for common barriers it
is available in closed form.

\emph{Activation profile.}
Choose activation levels $0<b_{\mathrm{in}}<b_{\mathrm{out}}$ and a smooth
$\theta\colon\R\to[0,1]$ with
\begin{equation}
 \theta(r)=1\quad(r\leq b_{\mathrm{in}}),
 \qquad
 \theta(r)=0\quad(r\geq b_{\mathrm{out}}).
 \label{eq:activation}
\end{equation}
We take $0<\theta(r)<1$ for
$b_{\mathrm{in}}<r<b_{\mathrm{out}}$, so the inactive region is exactly
$r\geq b_{\mathrm{out}}$.

\begin{remark}[Two localizations]
\label{rem:two-localizations}
The cutoff $\chi$ and the activation $\theta$ have different roles and are
evaluated at different stages.  The cutoff $\chi(b(q))$ defines the continuous
Poisson tensor through $\rho=(1-\chi)+\chi b$: its plateau gives the model
bracket, its transition changes the normal scaling, and its zero region gives
the canonical tensor.  The realization and raw step are built from that tensor.
The activation $\theta(b_{\raw})$ is evaluated only after the raw endpoint
has been computed.  It decides how much of the endpoint correction to apply.

We choose nested levels
\[
 0<b_{\mathrm{in}}<b_{\mathrm{out}}<\delta_0<\delta_1.
\]
Figure~\ref{fig:two-localizations} shows their roles on a common scale of
barrier values.
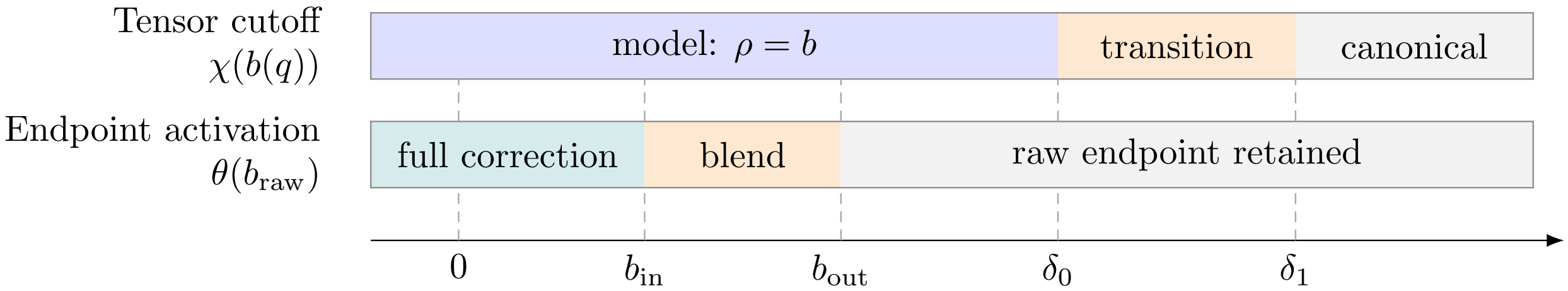
\begin{figure}[H]
\centering
\resizebox{\linewidth}{!}{%
\begin{tikzpicture}[x=1cm,y=1cm,font=\small,>=Latex]
 \node[anchor=east,align=right] at (0,1.5) {Tensor cutoff\\$\chi(b(q))$};
 \node[anchor=east,align=right] at (0,0.45) {Endpoint activation\\$\theta(b_{\raw})$};
 \fill[blue!13] (0.35,1.18) rectangle (7,1.82);
 \fill[orange!18] (7,1.18) rectangle (9.3,1.82);
 \fill[black!5] (9.3,1.18) rectangle (11.6,1.82);
 \draw[black!45] (0.35,1.18) rectangle (11.6,1.82);
 \node at (3.675,1.5) {model: $\rho=b$};
 \node at (8.15,1.5) {transition};
 \node at (10.45,1.5) {canonical};
 \fill[teal!16] (0.35,0.13) rectangle (3,0.77);
 \fill[orange!18] (3,0.13) rectangle (4.9,0.77);
 \fill[black!5] (4.9,0.13) rectangle (11.6,0.77);
 \draw[black!45] (0.35,0.13) rectangle (11.6,0.77);
 \node at (1.675,0.45) {full correction};
 \node at (3.95,0.45) {blend};
 \node at (8.25,0.45) {raw endpoint retained};
 \draw[->] (0.35,-0.38) -- (11.9,-0.38);
 \foreach \x/\lab in {1.2/0,3/b_{\mathrm{in}},4.9/b_{\mathrm{out}},7/\delta_0,9.3/\delta_1}{
   \draw[black!35,densely dashed] (\x,-0.38) -- (\x,0.13);
   \draw[black!35,densely dashed] (\x,0.77) -- (\x,1.18);
   \node[below] at (\x,-0.38) {$\lab$};
 }
\end{tikzpicture}}
\caption{Tensor localization and endpoint activation on a schematic barrier
scale.  Top: the localized profile equals $b$ up to $\delta_0$, transitions
between $\delta_0$ and $\delta_1$, and equals $1$ beyond $\delta_1$, where the
tensor is canonical.  Bottom: the endpoint correction is fully active up to
$b_{\mathrm{in}}$, blends to zero at $b_{\mathrm{out}}$, and retains the raw
endpoint thereafter.  The ordering $b_{\mathrm{out}}<\delta_0$ places every
actively corrected raw endpoint in the model plateau.}
\label{fig:two-localizations}
\end{figure}
Every raw endpoint where the correction is active has
$b_{\raw}<b_{\mathrm{out}}<\delta_0$, so it lies in the model plateau.
The realization and source evaluations may also meet the smooth transition
region, provided they remain in the common domains of
Proposition~\ref{prop:smooth-comparison}.

The smooth activation is applied after the exact--raw comparison has been established.
An endpoint with
$b_{\mathrm{out}}\leq b_{\raw}\leq\delta_0$ receives no correction even
though it lies in the region where the tensor is deformed.  The single-obstacle
experiments use the global model profile $\rho(b)=b$,
so only the endpoint activation is present there.
\end{remark}

\emph{Target and correction.}
The raw endpoint need not be safe, while the logarithmic construction supplies
a positive level with the same retained approximation.  We therefore use the
full positive target near the wall, retain an endpoint already beyond
$b_{\mathrm{out}}$, and blend these choices smoothly in between.  For a safe
starting state $x=(q,p)$, recalling the positive logarithmic target
\eqref{eq:bsafe}, set
\begin{align}
 y_{\raw}&=F_{\eps,\tau}(x),
 \qquad b_{\raw}=b(y_{\raw}),\notag\\
 b_{\safe}&=b_{\safe}(x,\eps,\tau)
 =b(x)\exp L_n(x,\eps,\tau)>0,\notag\\
 b_{\mathrm{targ}}&=(1-\theta(b_{\raw}))b_{\raw}
   +\theta(b_{\raw})b_{\safe},
 \label{eq:raw-target}\\
 s_{\mathrm{corr}}&=b_{\mathrm{targ}}-b_{\raw}
 =\theta(b_{\raw})(b_{\safe}-b_{\raw}).
 \label{eq:correction-s}
\end{align}
If $b_{\raw}\leq b_{\mathrm{in}}$, including any unsafe raw endpoint,
then $b_{\mathrm{targ}}=b_{\safe}>0$.  In the transition band,
$b_{\raw}>b_{\mathrm{in}}>0$, so the blend combines two positive values.
For $b_{\raw}\geq b_{\mathrm{out}}$, it leaves the already safe raw value
unchanged.  Thus the target is positive in every case.  Moreover,
Proposition~\ref{prop:safe-target} makes the required barrier displacement
$s_{\mathrm{corr}}$ of order $\eps^{n+1}$ in $C^1$ in the setting of
Proposition~\ref{prop:smooth-comparison}.  The transverse correction map converts this scalar displacement into an endpoint
correction of the same order, provided the required segment is in its domain.

\begin{definition}[Accepted barrier-safe map]
\label{def:accepted-safe-map}
Fix $(\eps,\tau)$ and the local map $F_{\eps,\tau}$ defined by the source
inverse.  With $y_{\raw}$ and $s_{\mathrm{corr}}$ as above, define the acceptance
domain
\[
 \mathcal A_{\eps,\tau}
 =\left\{x\in\operatorname{Dom}(F_{\eps,\tau}):
   b(x)>0,\quad
   \theta(b_{\raw}(x))=0\ \text{or}\
   (y_{\raw}(x),t s_{\mathrm{corr}}(x))\in\mathcal V
   \text{ for every }t\in[0,1]\right\}.
\]
For $x\in\mathcal A_{\eps,\tau}$, the accepted barrier-safe map is
\begin{equation}
 F_{\eps,\tau}^{\safe}(x)
 =\begin{cases}
   F_{\eps,\tau}(x),
     &\theta(b_{\raw})=0,\\[2pt]
   \mathfrak R(y_{\raw},s_{\mathrm{corr}}),
     &\theta(b_{\raw})>0.
  \end{cases}
 \label{eq:safe-map}
\end{equation}
If $x\notin\mathcal A_{\eps,\tau}$, the corrected step is not defined;
the implementation rejects or subdivides the step.
\end{definition}

Intuitively, $\mathcal A_{\eps,\tau}$ consists of safe starting states for
which the proposed step can be completed with a safe endpoint.  The raw step
must be defined.  If its endpoint satisfies $b_{\raw}\geq b_{\mathrm{out}}$,
no correction is needed and the raw endpoint is accepted.  Otherwise, the
correction map $\mathfrak R(y_{\raw},t s_{\mathrm{corr}})$ must be defined
for every $t\in[0,1]$, from zero displacement to the full correction.
The raw endpoint may itself be unsafe, provided the correction is well
defined and brings it to the positive target.  If the required correction
is unavailable, the step is rejected or subdivided.  The complete
implementation is summarized in Algorithm~\ref{alg:accepted-step}.

\begin{example}[Radial correction for a disk]
\label{ex:radial-correction}
For the disk barrier \eqref{eq:circle-barrier}, a convenient explicit realization
of the target that leaves $p$ unchanged is
\begin{equation}
 q_{\mathrm{new}}
 =a+\sqrt{\frac{R^2+2b_{\mathrm{targ}}}{|q_{\raw}-a|^2}}
       (q_{\raw}-a),
 \qquad
 p_{\mathrm{new}}=p_{\raw}.
 \label{eq:radial-correction}
\end{equation}
Indeed, $|q_{\mathrm{new}}-a|^2=R^2+2b_{\mathrm{targ}}$, and hence
$b(q_{\mathrm{new}})=b_{\mathrm{targ}}$ as required.
\end{example}

\begin{theorem}[Order-preserving exact node safety]
\label{thm:main-safety}
On every accepted step starting at $b(x)>0$,
\begin{equation}
  b(F_{\eps,\tau}^{\safe}(x))>0.
  \label{eq:exact-node-safety}
\end{equation}
This conclusion is exact and does not require a comparison estimate.

In the setting of Proposition~\ref{prop:smooth-comparison}, suppose the raw
Poisson estimate \eqref{eq:raw-defect-eps} holds on a common open set of accepted
initial states where the correction is defined smoothly.
For compact $K$ in that domain, assume that all active correction segments lie
in a fixed compact subset of $\mathcal V$, uniformly for sufficiently small
$|\eps|$ and $\tau\in J$.  Then
\begin{align}
 \|F_{\eps,\tau}^{\safe}-F_{\eps,\tau}\|_{C^1(K)}
 &=\cO(\eps^{n+1}),
 \label{eq:safe-map-close}\\
 \bigl\|DF_{\eps,\tau}^{\safe}\Pi_b
   (DF_{\eps,\tau}^{\safe})^{\mathsf T}
   -\Pi_b\circ F_{\eps,\tau}^{\safe}\bigr\|_{C^0(K)}
 &=\cO(\eps^{n+1}).
 \label{eq:safe-defect-eps}
\end{align}
If the raw dynamic estimate \eqref{eq:raw-dynamic-eps} also holds, then
\begin{equation}
 F_{\eps,\tau}^{\safe}-\Phi_{X_H}^{\eps\tau}
 =\cO(\eps^{n+1})+\cO(\tau^{m+1}).
 \label{eq:safe-dynamic-eps}
\end{equation}
Under this compact-containment condition, all estimates are compact-uniform up
to $\widetilde Z$.  The corrected map is
also a local diffeomorphism for sufficiently small $|\eps|$.
\end{theorem}

\begin{proof}
The barrier-shift property gives
$b(F_{\eps,\tau}^{\safe})=b_{\mathrm{targ}}$.  In the fully active region this is
$b_{\safe}>0$.  In the transition region, $b_{\raw}>b_{\mathrm{in}}>0$, so
$b_{\mathrm{targ}}$ is a convex combination of two positive values.  The inactive
region has $b_{\raw}\geq b_{\mathrm{out}}>0$.  This proves
\eqref{eq:exact-node-safety}.

By Proposition~\ref{prop:safe-target},
$s_{\mathrm{corr}}=\cO(\eps^{n+1})$ in $C^1$.  Smoothness of $\mathfrak R$ on
the fixed compact subset of $\mathcal V$ and $\mathfrak R(y,0)=y$ yield
\eqref{eq:safe-map-close}.  Write
$F^{\safe}=F+R$ with $R=\cO(\eps^{n+1})$ in $C^1$.  Then
\[
 D F^{\safe}=DF+\cO(\eps^{n+1}),\qquad
 \Pi_b\circ F^{\safe}=\Pi_b\circ F+\cO(\eps^{n+1}).
\]
These estimates together with the raw Poisson bound prove
\eqref{eq:safe-defect-eps}.  Adding the correction estimate to the raw dynamic
estimate proves \eqref{eq:safe-dynamic-eps}.  Since $F_{0,\tau}=\Id$,
the corrected maps are $C^1$-close to the identity for small $|\eps|$ and hence
are local diffeomorphisms.
\end{proof}

\begin{remark}[Node safety is not path safety]
\label{rem:node-not-path}
Equation \eqref{eq:exact-node-safety} concerns the accepted endpoint.  A raw
interpolating curve may cross the obstacle and return, and a transverse correction from
a negative raw endpoint necessarily crosses $\widetilde Z$ as an algebraic displacement.  A
continuous collision-free guarantee requires a separate certified dense output,
interval enclosure, or substepping rule proving $b(\gamma(s))>0$ throughout the
physical step.  The correction segment itself is not interpreted as a physical
trajectory.
\end{remark}

\section{Implementation and extensions to several objects}
\label{sec:extensions}

\subsection{Practical accepted-step algorithm}
\label{subsec:practical-algorithm}

Algorithm~\ref{alg:accepted-step} summarizes the construction for fixed orders
$(n,m)$, realization parameter $\eps$, and HJ time $\tau$, with physical time
increment $h=\eps\tau$.  It uses the polynomial $S_{\eps,\tau}^{[m]}$ and raw
map $F_{\eps,\tau}$ of Section~\ref{sec:khj}, and forms the safety target from
the degree-$n$ jet in $\eps$, holding $\tau$ fixed, as in
Section~\ref{sec:discrete-safety}.

\begin{algorithm}[htbp]
\caption{One barrier-safe Poisson step}
\label{alg:accepted-step}
\begin{algorithmic}[1]
\Require Barrier--Poisson Hamiltonian data $(M,\Pi_b,H,b)$; safe state $x\in M$
with $b(x)>0$; parameters $(\eps,\tau)$; truncation orders $(n,m)$; activation profile
$\theta$; and transverse correction map $\mathfrak R\colon\mathcal V\subset M\times\R\to M$
\Ensure Accepted state $x^+=F_{\eps,\tau}^{\safe}(x)$, or rejection with subdivision
\State Build or evaluate the order-$n$ realization maps
$\widehat\alpha_\eps,\widehat\beta_\eps$ and the degree-$m$ HJ polynomial
$S_{\eps,\tau}^{[m]}$
\State Solve the source equation \eqref{eq:source-solve}, following the solution
from $\widehat x=x$ at $\tau=0$ with $\eps$ fixed
\If{the source residual, conditioning, or source-domain test fails}
  \State \Return reject the step and request subdivision
\EndIf
\State Evaluate the raw endpoint $y_{\raw}\gets F_{\eps,\tau}(x)$ and
$b_{\raw}\gets b(y_{\raw})$
\If{$\theta(b_{\raw})=0$}
  \State $x^+\gets y_{\raw}$
  \State \Return $x^+$
\EndIf
\State Compute the degree-$n$ jet $U_n$ of $b(F_{\eps,\tau}(x))/b(x)$ in $\eps$,
holding $\tau$ fixed, in symbolic or jet arithmetic
\State Form $L_n$, $b_{\safe}\gets b(x)e^{L_n}$, and the activated target
$b_{\mathrm{targ}}$ from \eqref{eq:raw-target}
\State Set $s_{\mathrm{corr}}\gets b_{\mathrm{targ}}-b_{\raw}$
\If{$(y_{\raw},t s_{\mathrm{corr}})\notin\mathcal V$ for some $t\in[0,1]$, or a
certified correction-domain test fails}
  \State \Return reject the step and request subdivision
\EndIf
\State $x^+\gets\mathfrak R(y_{\raw},s_{\mathrm{corr}})$
\State \Return $x^+$
\end{algorithmic}
\end{algorithm}

The order estimates apply on the common domains of
Proposition~\ref{prop:smooth-comparison}; realization and source evaluations
need not stay inside the model plateau.  The barrier quotient in the algorithm is formed before
floating-point substitution; the invariant-ideal lemma supplies its smooth
near-wall interpretation.
Automatic or implicit differentiation of the converged source equation gives
\begin{equation}
 D_x\widehat x=-(D_{\widehat x}R)^{-1}D_xR,
\label{eq:implicit-derivative}
\end{equation}
for a residual equation $R(\widehat x,x)=0$.  Here $\widehat x$ is the auxiliary
base point on the Lagrangian graph introduced in Section~\ref{ssec:hj-map},
determined by the source equation \eqref{eq:source-solve} with initial state $x$.
This derivative is used when the Poisson defect
or a tangent map is required; finite differences are not needed for the primary
diagnostic.

\subsection{Several disjoint obstacles}
\label{subsec:multiple-obstacles}

Let $b_i\colon Q\to\R$, $1\leq i\leq N$, be regular defining functions for
pairwise disjoint obstacles.  A product barrier is unsuitable for the global
moving-frame formula: although it can be regular near its zero set, its gradient
may vanish at positive levels between obstacles.  Instead choose mutually disjoint
boundary neighborhoods and localize the modification there using one-sided smooth
cutoffs $\chi_i$ satisfying
\begin{equation}
 \chi_i=1\quad(-\delta_i<b_i\leq\delta_{0,i}),
 \qquad
 \chi_i=0\quad(b_i\geq\delta_{1,i}),
 \qquad 0<\delta_{0,i}<\delta_{1,i},
 \label{eq:multi-cutoff}
\end{equation}
with the transition confined to the safe side; equivalently, each obstacle
carries the localized profile $\rho_i=(1-\chi_i)+\chi_i b_i$ of
Definition~\ref{def:barrier-profile}.  On the working domain
$Q_{\boldsymbol\delta}=\bigcap_i\{b_i>-\delta_i\}$, define
\begin{equation}
 B(q)=I+\sum_{i=1}^N\chi_i(b_i(q))(b_i(q)-1)P_{N,i}(q),
 \qquad
 P_{N,i}=\frac{\grad b_i\grad b_i^T}{|\grad b_i|^2}.
 \label{eq:localized-frame}
\end{equation}
The projectors are referenced only inside their regular boundary neighborhoods.  Because the
modified regions are disjoint, at most one summand is nonzero at each point.  Near
$Z_i$ the frame is exactly $P_{T,i}+b_iP_{N,i}$; in the safe transition its normal
eigenvalue is $(1-\chi_i)+\chi_i b_i>0$; and away from every boundary neighborhood it is the
identity.

\begin{proposition}[Localized multi-obstacle geometry]
\label{prop:multi-geometry}
The tensor induced by $p=B^{\mathsf T}\bar p$ and \eqref{eq:localized-frame} is a smooth Poisson
structure on $T^*Q_{\boldsymbol\delta}$.  Its only critical hypersurfaces are the
lifts $Z_i=\{b_i=0\}$, and it agrees with the single-barrier model near each one.
Every continuous Hamiltonian trajectory starting in
$\bigcap_i\{b_i>0\}$ remains there for its entire interval of existence.
\end{proposition}

\begin{proof}
Away from the $Z_i$, the frame is invertible and the tensor is the push-forward of
the canonical tensor.  Near $Z_i$, all other cutoffs vanish and
Theorem~\ref{thm:barrier-poisson} supplies the smooth extension and rank statement.
For safety, suppose $t_*$ were the first time a barrier $b_i$ reached zero.  On a
time interval immediately preceding $t_*$ the trajectory lies in the plateau
$\chi_i=1$, where $\dot b_i=b_i a_{H,i}$.  Formula
\eqref{eq:barrier-exponential} contradicts $b_i(t_*)=0$.
\end{proof}

For the discrete correction choose activation levels
$0<b_{\mathrm{in},i}<b_{\mathrm{out},i}<\delta_{0,i}$.  Wherever a correction
is active, work on the common domains of
Proposition~\ref{prop:smooth-comparison}.  At most one obstacle
is active at a raw endpoint.  Apply \eqref{eq:Un}--\eqref{eq:safe-map} using its
barrier $b_i$ and its transverse correction map.  A fixed positive separation margin ensures that the
$\cO(\eps^{n+1})$ correction cannot activate or cross a second obstacle for
sufficiently small $|\eps|$.

\begin{corollary}[Discrete safety for disjoint obstacles]
\label{cor:multi-safety}
Suppose the boundary neighborhoods in which the structure is modified are disjoint,
the activation bands lie strictly
inside their respective plateaux, the local maps and corrections satisfy the
domain conditions of Proposition~\ref{prop:smooth-comparison} and
Theorem~\ref{thm:main-safety}, respectively, and the inactive obstacles have a
uniform positive separation margin wherever a correction is active.
Then, for sufficiently small $|\eps|$, the componentwise correction is exactly
accepted-node safe for every obstacle and has Poisson defect $\cO(\eps^{n+1})$.
\end{corollary}

\begin{proof}
A near-identity exact Poisson comparator preserves each local rank-drop component,
so Lemma~\ref{lem:invariant-ideal} applies to the active $b_i$.  The active target is
positive by Proposition~\ref{prop:safe-target}.  The correction is
$\cO(\eps^{n+1})$ in $C^1$, while the separation margin keeps every inactive
barrier positive.  Theorem~\ref{thm:main-safety} then applies on the common domain.
\end{proof}

\section{Numerical experiments}
\label{sec:experiments}

We test accepted-node safety, approximation orders, and computational cost.
Full parameters, code, and numerical data, including discarded roundoff points
and unsuccessful checks, accompany the manuscript.  Source equations are solved
implicitly, and state errors are measured against high-accuracy DOP853
references.  The Poisson-map defect is
\begin{equation}
 E_\Pi(F;x)=
 \left\|DF(x)\Pi_b(x)DF(x)^T-\Pi_b(F(x))\right\|_F,
 \label{eq:numerical-defect}
\end{equation}
with Jacobians obtained by automatic and implicit differentiation.

\subsection{Active rescues and node-versus-path safety}
\label{ssec:exp-rescues}

\begin{figure}[htbp]
\centering
\includegraphics[width=\textwidth]{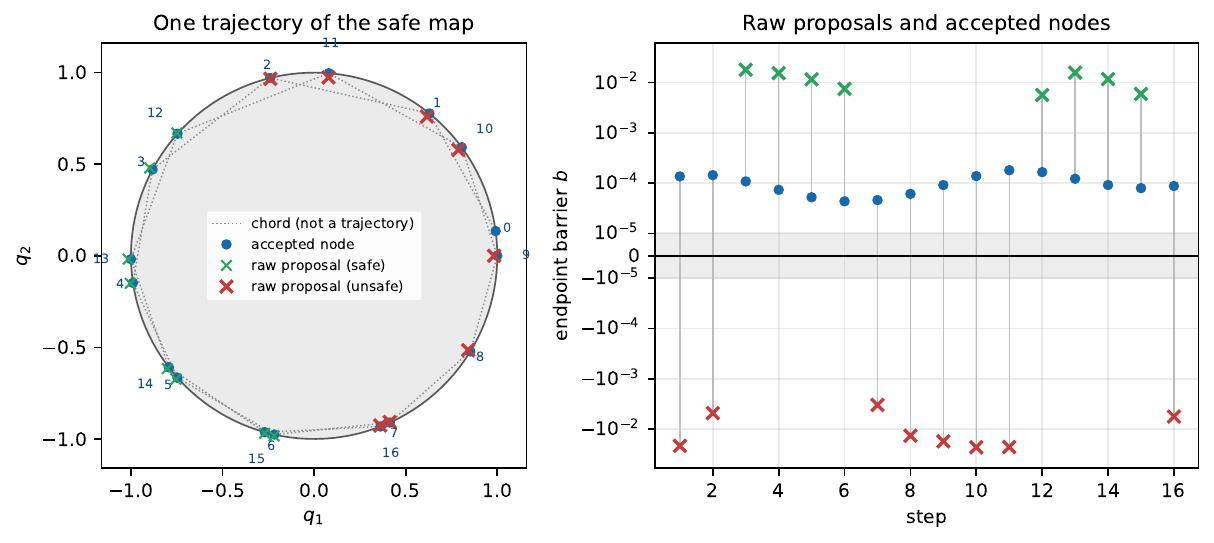}
\caption{Sixteen safe steps with $n=2,m=3$ and $h=0.25$.  Left: accepted
nodes and raw proposals from the same starting states; the numbered nodes
give their order, and dotted chords illustrate the failure of path safety.
Right: raw and accepted barrier values.  Eight unsafe proposals are corrected
to positive values; raw proposals are not propagated.}
\label{fig:n2-evolution}
\end{figure}

For the unit-circle barrier $b(q)=(|q|^2-1)/2$ and Hamiltonian
\begin{equation}
 H(q,p)=1.5p_1+\frac12|p|^2+0.02|q|^4
           +0.06q_1q_2+0.02|p|^4,
 \label{eq:property-H}
\end{equation}
we take $n=2$, $m=3$ and iterate
\begin{equation}
 x_{k+1}=F_h^{\safe}(x_k)
 \label{eq:iterated-safe-experiment}
\end{equation}
for sixteen steps at $h=0.25$, starting from the safe state supplied in the
code.  At each $x_k$, the raw proposal $y_k^{\raw}=F_h(x_k)$ is recorded
but not propagated.  Eight raw proposals are unsafe, whereas every accepted
node remains safe (Figure~\ref{fig:n2-evolution}).  Every straight chord
between successive accepted nodes nevertheless intersects the disk: node
safety does not certify an interpolated path.

\subsection{Decoupling geometric and dynamic order}
\label{ssec:exp-orders}

We implement the corrected barrier-safe method
$F_{\eps,\tau}^{\safe}$ defined in \eqref{eq:safe-map}, including the
positive logarithmic target and transverse endpoint correction.
The raw K--HJ map is also evaluated for comparison.

Using the same unit-circle tensor, we take
\begin{equation}
 H(q,p)=\frac12|p|^2+0.30|q|^2+0.04|q|^4
 \label{eq:n8-H}
\end{equation}
and the fixed state
\begin{equation}
 x_\star=\bigl(\sqrt{1.03}\,e_r,-0.35\,e_r+0.8\,e_\theta\bigr),
 \qquad b(x_\star)=0.015.
 \label{eq:n8-state}
\end{equation}
Here $e_r=(\cos\varphi_\star,\sin\varphi_\star)$ and
$e_\theta=(-\sin\varphi_\star,\cos\varphi_\star)$ at
$\varphi_\star=0.37$ radians.  This specifies a state near the wall with
radial momentum $-0.35$ and tangential momentum $0.8$; the code evaluates its
Cartesian coordinates at full precision.

All one-step comparisons restart from $x_\star$ on eleven step sizes
between $h=0.05$ and $0.40$.  State-error fits use all eleven points.
For the fixed-$m$ sweep, each geometric diagnostic uses its own resolved
window before roundoff; this data-dependent selection is a heuristic, and
the complete data and successive-pair slopes are supplied.  For the fixed-$n$
sweep, geometric fits use the common window
$h\in\{0.40,0.35,0.30,0.25,0.20\}$, chosen in advance.

We use the Hamilton--Jacobi construction described in
Section~\ref{ssec:hj-map}.  The generating polynomials used here have
vanishing even Taylor coefficients through degree six, so
$m=1,2$ give the same map, as do
$m=3,4$.  The distinct truncations $m=2,4,6$ have predicted one-step
state-error slopes $3,5,7$ when the realization error is subdominant.

\begin{figure}[htbp]
\centering
\includegraphics[width=\textwidth]{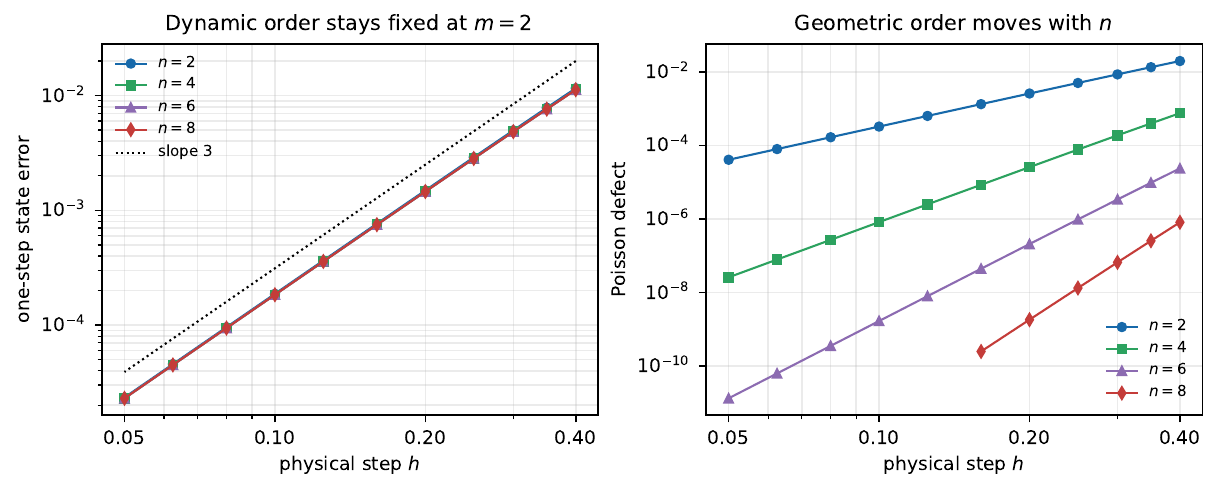}
\caption{Safe map at fixed $m=2$: state error retains slope three as $n$
increases, while the Poisson defect follows slopes $3,5,7,9$.  Only resolved points
are plotted; all points are retained in the accompanying data.}
\label{fig:orders}
\end{figure}

\begin{figure}[htbp]
\centering
\includegraphics[width=\textwidth]{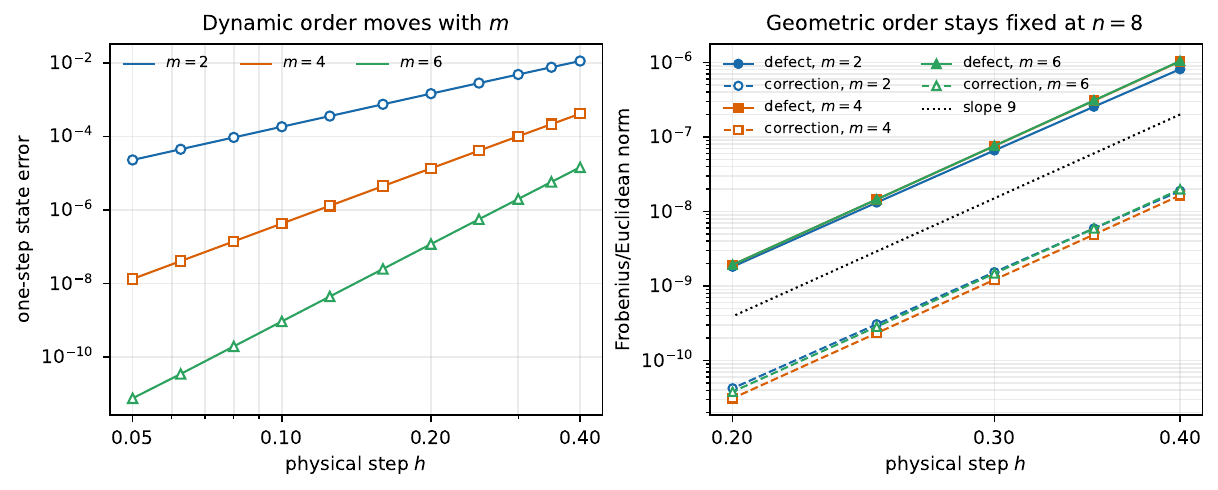}
\caption{Fixed $n=8$.  Left: raw state-error curves and safe state-error
markers overlap at plotting resolution, with slopes near $3,5,7$ for
$m=2,4,6$.  Right: safe-map Poisson defects and correction norms retain
slope nine over the common five-step geometric fit window.}
\label{fig:dynamic-orders}
\end{figure}

At fixed $m=2$, increasing $n$ through $2,4,6,8$ leaves the state-error
slope approximately three, while the Poisson defect has fitted slopes
near $n+1$ (Figure~\ref{fig:orders}).  Conversely, fixing $n=8$ and
raising $m$ through $2,4,6$ gives state-error slopes approximately $3,5,7$,
while the Poisson defect and endpoint correction retain slopes near nine
(Figure~\ref{fig:dynamic-orders}).  Every safe endpoint is positive.
These results concern the tested state; roundoff and the choice of fit
window limit broader empirical conclusions.

\subsection{One long-time orbit}
\label{ssec:exp-longtime}

\begin{figure}[htbp]
\centering
\includegraphics[width=\textwidth]{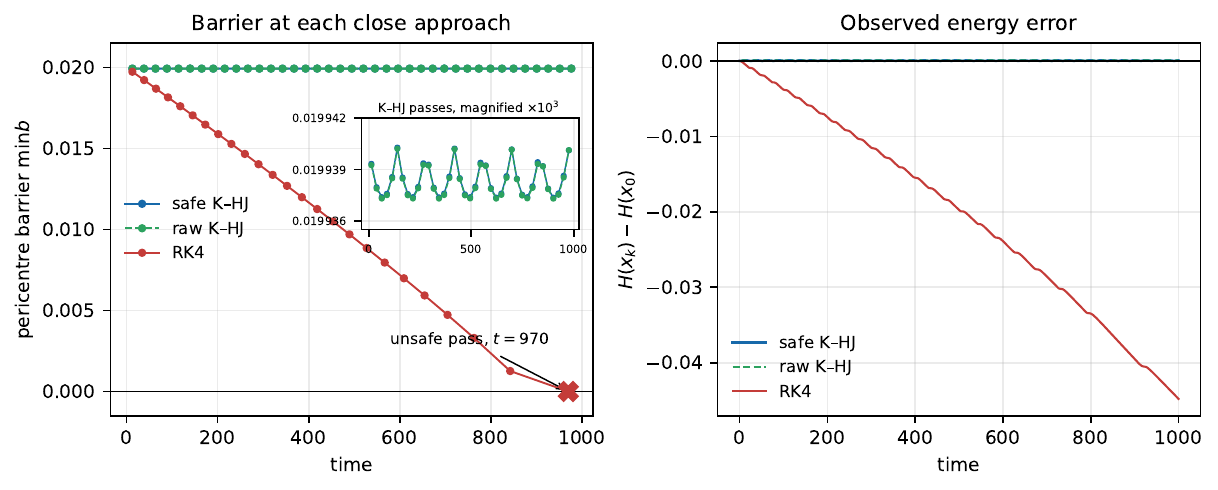}
\caption{Orbit to $T=1000$ at $h=0.20$.  Left: minimum sampled barrier
between successive inward-to-outward radial turning events, detected by
$q_{k-1}\cdot\dot q(x_{k-1})<0\leq q_k\cdot\dot q(x_k)$ and plotted at
$t_k$; the first interval starts at $t=0$.  Each minimum uses a new interval.
RK4 crosses the wall at $t=970$, while both K--HJ variants remain safe.
The inset zooms into the K--HJ values.  Right: observed signed energy error.}
\label{fig:n8-longtime}
\end{figure}

For \eqref{eq:n8-H}, we prescribe radial turning points at
$b_{\min}=0.020$ and $|q|_{\max}=1.6$, starting from
\begin{equation}
 x_0=(1.6,0,0,p_{\theta,0}),\qquad p_{\theta,0}\approx0.9610.
\end{equation}
The positive tangential momentum is determined by conservation of energy
and angular momentum at the two turning points; its full-precision value
is supplied in the code.  With $n=8,m=4$, $h=0.20$ and $T=1000$, both raw
and safe K--HJ retain all $5001$ nodes outside the disk, whereas equal-step
RK4 first violates the barrier at $t=970$ (Figure~\ref{fig:n8-longtime}).
The smaller K--HJ energy drift is an observation for this orbit, not a
general energy-preservation guarantee.

\subsection{Several obstacles}
\label{ssec:exp-obstacles}

\begin{figure}[htbp]
\centering
\includegraphics[width=\textwidth]{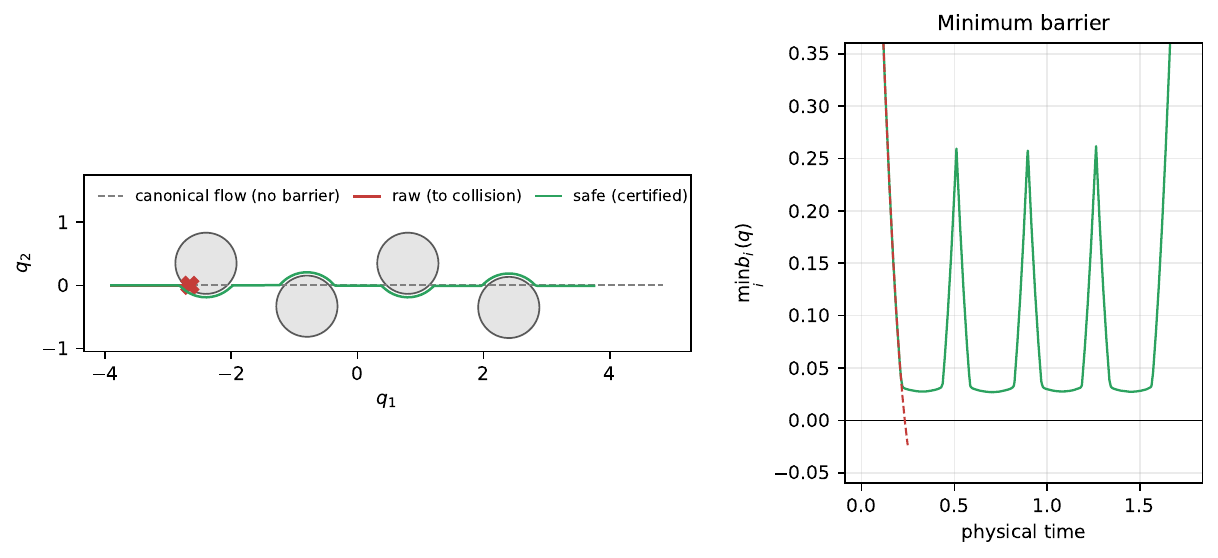}
\caption{Four obstacles under the same drift Hamiltonian.  Left:
canonical flow, colliding raw fixed-step run, and accepted polyline with
certified clearance $0.0527$.  Right: minimum barrier over the four
obstacles along each run.}
\label{fig:gauntlet}
\end{figure}

The localized tensor is tested on four disks of radius $0.485$ centred at
$(-2.4,0.35)$, $(-0.8,-0.33)$, $(0.8,0.35)$ and $(2.4,-0.35)$,
with $H(q,p)=5p_1$ and initial state $(-3.9,0,1,0)$.
The canonical flow crosses all four disks, and a raw fixed-step run at
$h=0.125$ collides at $t=0.25$.  The accepted-step wrapper with chord
certification reaches the goal in $150$ links, with minimum clearance
$0.0527$ against a required $0.01$ buffer
(Figure~\ref{fig:gauntlet}).  The largest accepted correction is
$3.0\times10^{-14}$: avoidance in this resolved example is supplied by
the localized tensor, with path safety certified separately.

\subsection{Computational cost}
\label{ssec:exp-cost}

Table~\ref{tab:cost} compares one step at $x_\star$, $n=8,m=4$ and
$h=0.20$.  Timings are medians with compilation excluded and depend on the
implementation.  RK4 has the smaller state error, while safe K--HJ has the
smaller Poisson defect and guarantees node safety.

\begin{table}[htbp]
\centering
\caption{One-step cost and accuracy at $x_\star$ with $n=8,m=4$ and
$h=0.20$.  The safe timings include the raw solve and correction;
the tangent row also includes the full map Jacobian.}
\label{tab:cost}
\begin{tabular}{lccc}
\toprule
Quantity & raw K--HJ & safe K--HJ & RK4\\
\midrule
Time per step, with tangent (ms) & 40.3 & 61.5 & 0.153\\
Time per step, value only (ms) & 30.1 & 37.9 & 0.153\\
One-step state error & $1.36\times10^{-5}$ & $1.36\times10^{-5}$ & $2.30\times10^{-6}$\\
Poisson defect & $2.01\times10^{-9}$ & $1.92\times10^{-9}$ & $6.49\times10^{-6}$\\
Exact node safety & no & yes & no\\
\bottomrule
\end{tabular}
\end{table}

\section{Conclusion}
\label{sec:conclusion}

A collision wall can be encoded as the critical hypersurface of a smooth
$b$-Poisson tensor built from a barrier profile; a localized profile confines
the deformation to a boundary neighborhood and leaves the bracket canonical away from the
obstacles.  This turns
continuous safety into the barrier law $\dot b=\rho(b)\,a_H$: the safe
component is invariant for \emph{every} Hamiltonian of the constructed bracket.  Finite-order symplectic-realization integrators
reproduce this geometry to a prescribed realization order $n$, while the
Hamilton--Jacobi truncation order $m$ controls a separate contribution to the
flow error.  Truncation can lose the exact multiplicative barrier law and,
with it, positivity.  Exponentiating the $\varepsilon$-truncated logarithm of the
barrier multiplier and realizing the positive target by a transverse correction map restores
the sign exactly at every accepted node while changing the raw map only at the
first neglected order.  One accepted step therefore performs two conservations
at once: the safety invariant exactly, and the Poisson geometry to order $n$.

The experiments exhibit active rescues and the separation of geometric and
state-error orders on the tested states.  The correction repairs eight unsafe
proposals in a sixteen-step run.  The localized tensor also supports avoidance
of four obstacles with separately certified polyline clearance.  The long-time
comparison illustrates persistence of safety, at a substantial computational
cost relative to the tested
RK4 implementation. 

The guarantees carry their stated boundaries: safety is certified at accepted
nodes, and along a displayed path only where a chord certificate is computed;
the error relative to the exact flow retains the separate geometric and
Hamilton--Jacobi contributions; and no long-horizon backward-error or energy
statement is claimed.  Three continuations seem natural: barriers depending on
momenta as well as positions, a backward-error analysis of the iterated
corrected map, and more efficient evaluation of the high-order jet and
implicit source solve.

\section*{Acknowledgements}

DMdD and MV acknowledge financial support from grants 
PCI2024-155047-2 and PID2022-137909NB-C21,
MV from grant PID2024-155187OB-I00 and DMdD from the Severo Ochoa Programme for Centres
of Excellence in R\&D (CEX2023-001347-S).
\section*{Declaration of AI use}

During the preparation and revision of this manuscript, the authors used
OpenAI Codex to assist with language editing, clarification of notation, and
\LaTeX{} formatting.  The authors take full responsibility for the content
of the manuscript, including its mathematical claims, computational results,
and conclusions.

\end{document}